\documentclass[reqno,12pt]{amsart}
\DeclareFontFamily{OML}{script}{}{}
\DeclareFontShape{OML}{script}{m}{it}
{ <5-20> rsfs10 }{}
\DeclareMathAlphabet{\mathscript}{OML}{script}{m}{it}
\usepackage{cite}
\usepackage{color}

\usepackage[pagewise]{lineno}

\usepackage{graphicx,graphics}
\usepackage[colorlinks=true]{hyperref}
\usepackage{amstext}
\usepackage{pifont}
\usepackage{amsthm}
\usepackage{bm}
\usepackage{amscd}
\usepackage{mathtools}
\usepackage{amssymb}
\usepackage{latexsym}
\usepackage{amsfonts}
\usepackage[notref,final]{showkeys}
\usepackage{esint}
\usepackage{enumerate}

\usepackage[ansinew]{inputenc}
\usepackage[encapsulated]{CJK}

\ifx\text\undefined
\newcommand{\text}{\mbox}
\fi
\ifx\operatorname\undefined
\newcommand{\operatorname}{\mathop}
\fi

\newcommand{\ki}{{\mbox{\raise.5ex\hbox{$\chi$}}\hspace{.2ex}}}

\renewcommand{\epsilon}{\varepsilon}

\renewcommand{\hat}{\widehat}
\newenvironment{eqa}{\begin{equation}%
		\begin{array}{rcl}}{\end{array}\end{equation}}
\newcommand\beqa{\begin{eqa}}
	\newcommand\eeqa{\end{eqa}}

\numberwithin{equation}{section}
\newtheorem{thm}{Theorem}[section]

\newtheorem{cor}[thm]{Corollary}
\newtheorem{lem}{Lemma}[section]
\newtheorem{rmk}[thm]{Remark}

\theoremstyle{definition}
\newtheorem{defn}[lem]{Definition}

\newcommand{\thmref}[1]{Theorem~\ref{#1}}

\newcommand{\lemref}[1]{Lemma~\ref{#1}}

\newcommand{\corref}[1]{Corollary~\ref{#1}}

\newcommand{\void}[1]{}

\newcommand\BR{{\mathbb R}}
\newcommand\BN{{\mathbb N}}

\newcommand{\bR}{{\mathbb R}}  

\begin{document}\begin{CJK}{UTF8}{gkai}

		\title[  Gradient Estimates for  $	\Delta_{p}(u^{\gamma})+ au^{r}|\nabla u|^{q}=0$ ]{Gradient Estimates for the doubly nonlinear diffusion equations   involving  a gradient nonlinearity on Complete Riemannian Manifolds }
		\author{Chen Guo and Zhengce Zhang}
		\date{\today}
		\address[Chen Guo]{School of Mathematics and Statistics, Xi'an Jiaotong University, Xi'an, 710049, P. R. China}
		\email{jasonchen123@stu.xjtu.edu.cn}
	
		\address[Zhengce Zhang]{School of Mathematics and Statistics, Xi'an Jiaotong University, Xi'an, 710049, P. R. China}
		\email{zhangzc@mail.xjtu.edu.cn}
		\thanks{Corresponding author: Zhengce Zhang}
		\thanks{Keywords: Doubly nonlinear diffusion equation; Liouville-type theorem;  Gradient estimate}
		\thanks{2020 Mathematics Subject Classification: 35B09, 35J92, 35R01, 53C21}

		\begin{abstract}
			We investigate the elliptic doubly nonlinear diffusion equations  involving a product of the function $u$ and its gradient on complete manifolds with Ricci curvature bounded from below. Instead of the Bernstein method, we employ the Nash-Moser iteration technique together with a modified ``pressure'' transformation, thereby obtaining Cheng-Yau type gradient estimates and establishing both the Liouville theorem and the Harnack inequality.  This generalizes the known results in Euclidean space, even though the corresponding result using the Bernstein method has not been established.
		\end{abstract}
		\maketitle		
		\section{Introduction}\label{Introduction}

		 	In this paper, we consider the following doubly nonlinear diffusion equation
			\begin{equation}\label{main equ}
				\Delta_{p}(u^{\gamma})+ au^{r}|\nabla u|^{q}=0
			\end{equation}
		    on a complete Riemannian manifold $(M^{n},g)$, where $n\ge 2$, $\gamma>0$, $p>1$, and $a,q,r$ are real numbers.   
		      $\Delta_{p} (u^{\gamma})$ denotes the usual doubly nonlinear diffusion operator, defined by
		    \begin{equation*}\label{defofdoublediffusion}
		    	\Delta_{p}(u^{\gamma})\triangleq \operatorname{div} (|\nabla(u^{\gamma})|^{p-2}\nabla(u^{\gamma})).
		    \end{equation*}
		    
	 We aim to  derive some  gradient estimates and Liouville theorems for positive solutions to equation \eqref{main equ}.  	
		The motivation of this work grew out of specific aspects of research relevant to seminal Liouville-type results and the study of equations with nonlinear gradient terms. In the semilinear case with $\gamma=1,a=1,q=0$, \eqref{main equ} reduces to  the well-known  Lane-Emden equation
		\begin{equation}\label{LaneEmden equ}
			\Delta u + u^{r}=0.
		\end{equation}
		
		The  canonical result for \eqref{LaneEmden equ} was established  by Gidas and Spruck \cite{GS}. They combined the geometric vector field first introduced by Obata \cite{O1} with the Bernstein method to investigate \eqref{LaneEmden equ} and proved that any solution must be identically zero if $1< r<\frac{n+2}{n-2}$. This result holds both in Euclidean space $\mathbb{R}^{n}$ and general Riemannian manifolds with nonnegative Ricci curvature. As a direct corollary, they proved that every $C^{2}$ harmonic function on an $n$-dimensional Riemannian manifold with nonnegative Ricci tensor is constant (see Corollary 6.1 in \cite{GS}), which was originally derived by Cheng and Yau\cite{CY}.
		
		If we relax the restriction in the previous scenario, i.e., allow the parameter $q$ to be nonzero, then \eqref{main equ} reduces to the following prototype
		\begin{equation}\label{LaneEmden equ with gradient}
			\Delta u + u^{r}|\nabla u|^{q}=0.
		\end{equation}
		
  	 This equation generalizes the Hamilton-Jacobi equation, which is recovered when 
	 $r=0$. Using the direct Bernstein method, Lions \cite{L1} demonstrated that any $C^{2}$ solution of \eqref{LaneEmden equ with gradient} with $r=0$ and $q>1$ in $\mathbb{R}^{n}$ must be constant. 
		 Bidaut-V\'{e}ron, Huidobro and V\'{e}ron \cite{BMGL} studied the
		nonexistence of positive solutions in $\mathbb{R}^{n}$ with $n\ge 2, r+q>1, r\ge 0$ and $ 0\le q<2$. Their approach, combining the pointwise Bernstein method and a crucial Keller-Osserman estimate, showed that if $r,q$ additionally satisfy either 
		\begin{gather*}\label{condition in thmB of BMGL}
			1\le r<\frac{n+3}{n-1},\quad r+q-1<\frac{4}{n-1}
			\intertext{or}
			0\le r<1,\quad r+q-1<\frac{(r+1)^{2}}{r(n-1)},
		\end{gather*}
		then any positive solution of \eqref{main equ} in $\mathbb{R}^{n}$ should be constant. 	Furthermore, they concluded that \eqref{LaneEmden equ with gradient} only admits the trivial solution  provided  $G(r,q)<0$, where
		$$G(r,q)=\left((n-1)^{2}q+n-2\right)r^{2}+b(q)r-nq^{2},$$
		$$b(q)=n(n-1)q^{2}-(n^{2}+n-1)q-n-2.$$
		
		By establishing a sharp existence result for nonconstant radial positive solutions of \eqref{LaneEmden equ with gradient} in $\mathbb{R}^{n}$ (see Theorem D in \cite{BMGL} for details), they conjectured that any positive solution of \eqref{LaneEmden equ with gradient}  is constant if $(r,q)$ lies in the second subcritical range $A_{2}(r,q)<0$, where 
		$$A_{2}(r,q)=(n-2)r+(n-1)q-\left(n+\frac{2-q}{1-q}\right)$$
		and $0\le q<1$. This conjecture is partially answered by Ma and Wu\cite{MW1} in $\bR^{n}$ in the case $0\le q\le\frac{1}{n-1}$ with the help of integral identities and they extended the range of $r,q$ to a new region characterized by a new polynomial $H(r,q)<0$ when $q> \frac{1}{n-1}$. Later, Dou, Shi, Wu and Zhu \cite{dou2025classificationpositivesolutionsclass} utilized the invariant tensor technique to study \eqref{LaneEmden equ with gradient} on complete noncompact Riemannian manifolds with nonnegative Ricci curvature.  They derived some new Liouville theorems and rigidity results for $0< q<\frac{1}{n-1}$. Besides, Filippucci, Pucci and Souplet \cite{FPS} complemented the case $q>2$ and proved the Liouville property for positive solutions of \eqref{LaneEmden equ with gradient} when $q>2$ and $r>0$.
	
		Another prototype of \eqref{main equ} arises from taking 
		$\gamma=1$, namely the quasilinear extension of \eqref{LaneEmden equ} and \eqref{LaneEmden equ with gradient},
	    \begin{equation}\label{Quaslinear LaneEmden equ with gradient}
	    	\Delta_{p} u + u^{r}|\nabla u|^{q}=0.
	    \end{equation}
		The Bernstein method has been applied by numerous researchers to the quasilinear case, and abundant results for equation \eqref{Quaslinear LaneEmden equ with gradient} have been obtained. Due to the vastness and depth of this topic, we refer to \cite{SZ,F,HWW1,WW2,WZ,CHZ,HHW2,HHW3,MV1} and the references therein. Unfortunately, whether the Bernstein method is applicable to equation \eqref{main equ} remains an open question.
		
			We pause here to comment on recent progress in  Cheng-Yau type gradient estimates for equation \eqref{Quaslinear LaneEmden equ with gradient}. Recently, He, Hu and Wang \cite{HHW3} applied the  Nash-Moser iteration technique to \eqref{Quaslinear LaneEmden equ with gradient} and derived the  following Cheng-Yau type gradient estimate 
			\begin{equation}\label{CY estimate}
				\sup_{B(o,\frac{R}{2})} \frac{|\nabla u|}{u}\leq C(n,p,q,r)\frac{(1+\sqrt K R)}{R}
			\end{equation}
			provided that either
			\begin{align}
				& a\left(\frac{n+1}{n-1}-\frac{q+r}{p-1}\right)\ge 0 \\
				\intertext{or}
				& 1<\frac{q+r}{p-1}<\frac{n+3}{n-1}.
			\end{align}

			The above conclusion removes complicated restrictions  and extends  the admissible range of parameters. For instance, compared with the aforementioned results in \cite{BMGL,MV1}, $r$ and $q$ are allowed to be negative and some extra restrictions are removed. Moreover, their approach based on iteration avoids the tedious calculation associated with applying the Bernstein method, because the latter, when used,  must satisfy the hypotheses of the  Keller-Osserman type lemma in order to obtain gradient estimates. Furthermore, their conclusion generalizes the previous results  for harmonic functions\cite{CY} and  $p$-harmonic functions \cite{WZ,KN,SW}.
			
			It is worthwhile mentioning that this iteration technique has been adapted to various equations such as the Lane-Emden equation\cite{HWW1,he2025optimalliouvilletheoremslaneemden}, which extends Serrin's classical result \cite{SZ} to general manifolds, the Hamilton-Jacobi equation \cite{HHW2} and other nonlinear equations with gradient structure \cite{HHW4,HWG}. However, very few results are available for the doubly nonlinear diffusion equation; it is therefore natural to ask whether this iteration approach can be applied to equations governed by the doubly nonlinear diffusion operator.
		   
		  The doubly nonlinear diffusion operator is a direct extension, in different cases, of the $p$-Laplacian $(\gamma=1)$, the porous medium operator $(\gamma>1,p=2)$, and the fast diffusion operator $(0<\gamma<1,p=2)$. It possesses genuine physical and geometric backgrounds. For further details, see \cite{LNVJV,GAS} and the references therein. 
	
	      In \cite{guo2025gradientestimatesdoublynonlinear}, the authors derived some Cheng-Yau type gradient estimates of \eqref{main equ} in the pure power case $q=0$. In the present work, we study the case with a gradient nonlinearity. The main theorem of this paper is as follows.
			\begin{thm}\label{thm1.1}
				Let $(M^{n},g)$ be a complete Riemannian manifold satisfying $\operatorname{Ric}(M)\ge -(n-1)K g$ for some constant $K\ge 0$. Assume $u$ is a $C^{1}$-positive solution to  equation \eqref{main equ} on the geodesic ball $B(o,R)\subset M$. For any  $\gamma>0$, if $a,n,p,q$ and $r$  satisfy one of the following conditions
				\begin{equation}\label{condition1 in thm1.1}
					a\left(\frac{n+1}{n-1}\gamma(p-1)-r-q\right)\ge 0\,;
				\end{equation}
				\begin{equation}\label{condition2 in thm1.1}
					\gamma(p-1)<q+r<\frac{n+3}{n-1}\gamma(p-1), \quad \forall a\in \BR,
				\end{equation}
				then there exists a  positive constant $C=C(n,p,q,r,\gamma)$ such that
				$$
				\sup_{B(o,\frac{R}{2})} \frac{|\nabla u|}{u}\leq C\frac{(1+\sqrt K R)}{R}.
				$$
			\end{thm}	
		    \begin{rmk}
		    	$\gamma$ is an arbitrary positive number in \thmref{thm1.1} with no extra restriction such as an upper bound.  We emphasize that \thmref{thm1.1} can not be derived from the results in He-Hu-Wang\cite{HHW3} by  by simply setting $v=u^{\gamma}$. A detailed explanation will be given later.
		    \end{rmk}
		    
		     \begin{rmk}
		    	\thmref{thm1.1} extends the results in \cite{HHW3,HWW1}, where the special case $\gamma=1$ was considered.
		    \end{rmk}  
			Through a refined analysis of the conditions of the above theorem, one can derive the following corollary.
			\begin{cor}\label{cor1.2}
					Let $(M^{n},g)$ be a complete Riemannian manifold satisfying $\operatorname{Ric}(M)\ge -(n-1)K g$ for some constant $K\ge 0$. Assume $u$ is a $C^{1}$-positive solution to  equation \eqref{main equ} on the geodesic ball $B(o,R)\subset M$.
					If
					\begin{align*}
						&a\ge 0 \quad \text{and} \quad q+r<\frac{n+3}{n-1}\gamma(p-1),
						\intertext{or}
						&a\le 0 \quad \text{and} \quad q+r>\gamma(p-1),
					\end{align*}
					then
						$$
					\sup_{B(o,\frac{R}{2})} \frac{|\nabla u|}{u}\leq C\frac{(1+\sqrt K R)}{R}.
					$$
			\end{cor}
			
			  From the local gradient estimate, we can directly obtain the following Liouville type result on a complete noncompact Riemannian manifold with nonnegative Ricci curvature and a Harnack inequality.
			 \begin{thm}\label{liouville}
			 	Let $(M^{n},g)$ be a complete noncompact Riemannian manifold with nonnegative Ricci curvature. If $a,n,p,q,r$ and $\gamma$ satisfy  the conditions in \corref{cor1.2}, then any positive solution of \eqref{main equ} must be constant.
			 \end{thm}
			 \begin{thm}\label{harnack}
			 Let $(M^{n},g)$ be a complete Riemannian manifold satisfying $\operatorname{Ric}(M)\ge -(n-1)K g$ for some constant $K\ge 0$. Assume $u$ is a $C^{1}$-positive solution to  equation \eqref{main equ}. If  $a,n,p,q,r$ and $\gamma$ satisfy \eqref{condition1 in thm1.1} or \eqref{condition2 in thm1.1}, then, for some fixed $y\in M$ and any $z\in M$, the following inequality holds
			 \begin{equation*}
			 	 e^{-C(n,p,q,r,\gamma)\sqrt{K}d(y,z)} \le\frac{u(z)}{u(y)}\le e^{C(n,p,q,r,\gamma)\sqrt{K}d(y,z)},
			 \end{equation*}
			  where $d(y,z)$ is the geodesic distance between $y$ and $z$.
			 \end{thm}
			 
			   For $p$-harmonic functions, Sung and Wang \cite{SW} studied the global  gradient estimate and proved the optimal constant is $C(n,p)=(n-1)/(p-1)$. Following the main line of demonstration of {\hspace{-0.03em}\cite[Theorem 2.2]{SW}} with suitable modifications, we can analogously obtain some global estimates for \eqref{main equ}.
			 
			 \begin{thm}\label{global estimate}
			      Let $(M^{n},g)$ be a complete noncompact Riemannian manifold with $\operatorname{Ric}(M)\ge -(n-1)K g$. Assume $u$ is a positive entire solution of \eqref{main equ} on $M$. We have the following statements.
			      
			      {\rm(i).} If 
			      \begin{equation}\label{first condition in global estimate}
			      	a\left(\frac{n+1}{n-1}\gamma(p-1)-r-q\right)\ge 0,\,
			      \end{equation}
			      
			      \hspace*{2em}then for any $x\in M$,  there holds
			      \begin{equation*}\label{first global estimate}
			      	    \frac{|\nabla u|}{u}(x)\le \frac{(n-1)\sqrt{K}}{\gamma(p-1)}\,;
			      \end{equation*}
			      
			      {\rm(ii).} If 
			      \begin{equation}\label{second condition in global estimate}
			      		\gamma(p-1)<q+r<\frac{n+3}{n-1}\gamma(p-1),\,
			      \end{equation}
			      
			      \hspace*{2em}then for any $x\in M$, there holds
			      \begin{equation*}\label{second global estimate}
			      	\frac{|\nabla u|}{u}(x)\le \frac{2\sqrt{K}}{\sqrt{q+r-\gamma(p-1)}\sqrt{\frac{n+3}{n-1}\gamma(p-1)-q-r}}\,.
			      \end{equation*}
			      
%
%
%
			 \end{thm}
			
	Before presenting the novelty and the method of this paper, we first stress that our main result cannot be deduced from the existing literature. It is tempting to reduce the equation \eqref{main equ} to a quasilinear equation of the form  \eqref{Quaslinear LaneEmden equ with gradient} by the simple power transformation $v=u^{\gamma}$ and then apply the results in \cite{HHW3} to obtain \thmref{thm1.1}.  However, in this case, $\gamma$ is a ``condition parameter'' and its value directly determines whether the transformed equation falls within the admissible range of \cite{HHW3}. This will impose an additional restriction on the range of  $\gamma$, even restricting it to a short interval. To show this, one can easily see that $z=u^{\gamma}$ satisfies 
	\begin{equation*}
			\Delta_{p} z + a' z^{r'}|\nabla z|^{q}=0,
	\end{equation*}
	where
	\begin{equation}
	a'=a\gamma^{-q} \quad \text{and} \quad r'=\frac{r+q}{\gamma}-q.
	\end{equation}  
	
	While conditions of the same form as \thmref{thm1.1} could be obtained, the known result is applicable only for those $\gamma$ satisfying the required interval condition, and hence does not cover the case of arbitrary $\gamma>0$. Notice that the exponent ratio
	\[ \frac{q+r'}{p-1}=\frac{1}{\gamma}\frac{q+r}{p-1}.\]
	 
	 This relation triggers the exponent-range restriction in \cite{HHW3}, thereby shrinking a problem valid for any $\gamma>0$ into one that holds only for $\gamma$ in a specific interval.
	 For instance,  the condition 
	 \begin{equation*}
	 	 1<\frac{q+r'}{p-1}<\frac{n+3}{n-1}
	 \end{equation*}
	 suggests a restrictive condition on $\gamma$ itself, namely $$\frac{q+r}{p-1}\frac{n-1}{n+3}<\gamma<\frac{q+r}{p-1}.$$
	Outside this interval, the transformed exponent ratio falls outside the admissible range of \cite{HHW3}, and the gradient estimate therein no longer applies. Similarly, the condition 
	\begin{equation*}
		a\left(\frac{n+1}{n-1}-\frac{q+r'}{p-1}\right)\ge 0
	\end{equation*}	
	again imposes a one-sided restriction on $\gamma$ (an upper or lower bound).	 Consequently, the direct substitution yields only a partial result with a restricted range of $\gamma$, and cannot recover the conclusion valid for all $\gamma>0$. Briefly stated,  the direct substitution forces 
	$\gamma$ to fit the admissible interval for 
	$q$ and $r$, thereby restricting $\gamma$; our approach uses the given $\gamma$ and 
	$p$ to prescribe the admissible conditions on 
	$q$ and $r$, leaving $\gamma$ free.
	
		     Now we comment briefly on the strategy of this paper. A key ingredient of our approach is a new modified nonlinear ``pressure'' transformation first introduced in\cite{guo2025gradientestimatesdoublynonlinear}. Set $b=\gamma-1/(p-1)$ and
		     \begin{align*}
		     	v=\begin{cases}
		     		\frac{\gamma}{b}u^{b}, \qquad &b>0,\\
		     		\frac{1}{p-1}\log u, \qquad &b=0,\\
		     		-\frac{\gamma}{b}u^{b},\qquad &b<0.
		     	\end{cases}
		     \end{align*}
		     
		    According to the sign of $b$, it translates \eqref{main equ} into  quasilinear equations 
		     satisfied by the pressure $v$ 
		     More precisely, the equation for $v$ takes the following form
		       \begin{alignat}{2}
		     	&\Delta_{p} v+ A v^{-1}|\nabla v|^{p}+ Bv^{C}|\nabla v|^{q}=0, \quad &&\gamma\neq \frac{1}{p-1};\label{equation1 with double} \\
		     	&\Delta_{p} v+ D|\nabla v|^{p}+ E e^{Fv}|\nabla v|^{q}=0, \quad &&\gamma= \frac{1}{p-1}. \label{equation2 with double}
		     \end{alignat}
		     Here, $A,B,C,D,E,F$ are some real constants.
		    It is worthy mentioning that  parameter $b$ is of fundamental importance throughout the proof. Actually, following the pressure transformation, the sign of 
		     $b$ yields three distinct equations, corresponding to $b>0$, $b=0$ and $b<0$. Even though \thmref{thm1.1} and other conclusions mentioned above show no dependence on 
		     $b$,  we have to discuss the three cases separately.
		       Then we apply the logarithmic transformation $\omega=e^{-\frac{v}{p-1}}$ to \eqref{equation1 with double}, and for \eqref{equation2 with double} we simply take $\omega=v$. Making use of  equations satisfied by $\omega$, we derive some  lower bounds for the linearization operator of $p$-Laplacian $\mathcal L(|\nabla \omega|^{2\alpha})$  (see \eqref{linearlized operator} for the explicit definition of $\mathcal{L}$). Finally, by employing integral estimates and the iteration procedure, we obtain the desired gradient estimates.
		     
		     The novelty of our approach is threefold. First, compared with the direct substitution $v=u^{\gamma}$, it covers a larger and more complete range of $\gamma$, which is divided exhaustively into three cases and treated separately. Second, $\gamma$  enters only the coefficients of the transformed equation and the choice of branch ($b>0, b=0$ or $b<0$). Third, to the best of our knowledge, this is the first time that such estimates have been discussed for the doubly nonlinear diffusion equation, and no such result is available in the previous literature. 
		     
		     However, some new difficulties arise in carrying out this approach. Besides the need to treat three different equations separately, the structure of the equation after the pressure transformation is new and has not been discussed previously; this requires a careful and separate analysis. 
		     Among the two equations for $v$, \eqref{equation2 with double} is easy to handle, whereas \eqref{equation1 with double} contains two product terms involving the function and its gradient, and is a special case of 
		      $$\Delta_{p} v+ a_{1}v^{p_{1}}|\nabla v|^{q_{1}}+a_{2}v^{p_{2}}|\nabla v|^{q_{2}}=0.$$
		      
		      As far as we know, gradient estimates for the above equation have not been discussed in the literature, even in those papers that employ the Bernstein method. Thanks to the special term $v^{-1}|\nabla v|^{p}$, the approach in \cite{guo2025gradientestimatesdoublynonlinear} still works. 
		         
			 The organization of the paper is as follows. In Section 2, we collect some necessary lemmas and make the pressure transformation to \eqref{main equ}. In Section 3, we are going to  derive a lower bound estimate for  the linearization operator $\mathcal{L}$ and carefully investigate  conditions for parameters $a,p,q,r$ and $\gamma$. Two key lemmas will be proved in this section. The core of the proof, involving integral estimates and the iteration process, will be given in Section 4. In Section 5, we prove Theorem 1.1 and some other results deduced from it. In the final section, we derive the global gradient estimates and prove Theorem 1.7.

\section{Preliminaries}
\subsection{Notations}
	Let $(M^{n},g)$ be an $n$-dimensional complete Riemannian manifold with the canonical form $\mathrm{d}V_{g}$. We always omit the volume form in the integrals for simplicity. $K$ is a nonnegative constant and $C(\cdot)$ means some positive constant that depends on some parameters in the bracket. We recall $b=\gamma-\frac{1}{p-1}$ and set
		\[ c=1+\frac{1}{b(p-1)},\quad s=\frac{r-1+q(1-b)}{b},\quad k=1-\frac{s+q}{p-1}.\]
	 Besides, we denote
	\[d_{1}=a b^{s}\gamma^{-q-s}(p-1)^{p-1-q},\quad d_{2}=a (-b)^{s}\gamma^{-q-s}(p-1)^{p-1-q}.\]
	
	Throughout this paper, the  positive solution of \eqref{main equ} is understood in the sense of distribution.
\begin{defn}\label{def of solution}
	A $C^{1}$ solution $u$ is said to be a positive weak solution of equation \eqref{main equ} in a domain $\Omega$ if for all $\phi\in C^{\infty}_{0}(\Omega)$, there holds
	\begin{equation*}
	-\int_{\Omega} |\nabla(u^{\gamma})|^{p-2}\langle \nabla(u^{\gamma}),\nabla \phi \rangle+\int_{\Omega} au^{r}|\nabla u|^{q}\phi=0.
	\end{equation*}
\end{defn}
	Although the doubly nonlinear diffusion operator is degenerate on the domain  $\left\{x\in M: u=0\right\}$ or $\left\{x\in M: |\nabla u|=0\right\}$, our calculation is carried out on the domain $\left\{|\nabla u|\neq 0\right\}$ for positive solutions. The elliptic regularity theory for nondegenerate equations ensures the smoothness of solutions.
Next, we recall  Saloff-Coste's Sobolev embedding inequality \cite[Theorem 3.1]{SL1}, which  plays a crucial role in the iteration process.
\begin{lem}\label{salof}
	Let $(M^{n},g)$ be an $n$-dimensional complete Riemannian  manifold satisfying $\operatorname{Ric}(M)\geq-(n-1)K g$, where $K$ is a nonnegative constant. For $n>2$, there exists a positive constant $C_n$, which only depends on $n$, such that for any geodesic ball $B\subset M$ of radius R and volume $V$,  
	$$
	\|f\|_{L^{\frac{2n}{n-2}}}^2\leq e^{C_n(1+\sqrt{K}R)}\,V^{-\frac{2}{n}}R^2\left(\int|\nabla f|^2+R^{-2}f^2\right)
	$$
	is valid for $f\in C^{\infty}_0(B)$. For $n\le 2$, the above inequality still holds with $n$ replaced by any fixed $\hat{n}>2$.
\end{lem}

	\subsection{Change of variables }\label{section2.2} We first use the following pressure transformation
	\begin{align}\label{equ 2.1}
		v=\begin{cases}
			\frac{\gamma}{b}u^{b}, \qquad &b>0,\\
			\frac{1}{p-1}\log u, \qquad &b=0,\\
			-\frac{\gamma}{b}u^{b},\qquad &b<0,
		\end{cases}
	\end{align}
	
	Notice that $v$ still remains positive when $b\neq 0$. Through a detailed calculation, we obtain the equation for $v$:
	\begin{alignat}{2}
		&\Delta_{p}v+b^{-1}v^{-1}|\nabla v|^{p}+a b^{s}\gamma^{-q-s} v^{s}|\nabla v|^{q}=0, \quad &&b> 0; \label{equation1 for v} \\[2pt]
		&\Delta_{p}v+(p-1)|\nabla v|^{p}+a(p-1)^{q}e^{(p-1)(r+q-1)v}|\nabla v|^{q}=0, \quad &&b=0; \label{equation2 for v} \\[2pt]
		&\Delta_{p}v+b^{-1}v^{-1}|\nabla v|^{p}-a(-b)^{s}\gamma^{-q-s} v^{s}|\nabla v|^{q}=0, \quad &&b< 0. \label{equation3 for v}
	\end{alignat}
	
In the second step, we apply the logarithmic transformation $\omega=-(p-1)\log v$ to both \eqref{equation1 for v} and \eqref{equation3 for v} when $b\neq 0$ , and set $\omega=v$ when $b=0$. Then $\omega$ satisfies
	\begin{alignat}{2}
		&      \Delta_{p}\omega-c|\nabla \omega|^{p}-d_{1}e^{k\omega}|\nabla \omega|^{q}=0, \quad &&b> 0; \label{equ1 for omega} \\[2pt]
		&\Delta_{p}\omega+(p-1)|\nabla \omega|^{p}+a(p-1)^{q}e^{(p-1)(r+q-1)\omega}|\nabla \omega|^{q}=0, \quad &&b=0; \label{equ2 for omega} \\[2pt]
		&\Delta_{p}\omega-c|\nabla \omega|^{p}+d_{2}e^{k\omega}|\nabla \omega|^{q}=0, \quad &&b< 0. \label{equ3 for omega}
	\end{alignat}
Define the linearization operator $\mathcal{L}$ of $p$-Laplacian 
\begin{align}\label{linearlized operator}
	\mathcal{L}(\psi)= \operatorname{div}\left(f^{p/2-1} A(\nabla \psi) \right ),
\end{align}
where $f = |\nabla \omega|^2$ and
\begin{align}\label{defofA}
	A(\nabla\psi) = \nabla\psi+(p-2)f^{-1}\langle \nabla \psi,\nabla \omega\rangle \nabla \omega.
\end{align}
The following lemma from \cite{HWW1,HHW3} gives the expression of $\mathcal L(f^\alpha)$ for any $\alpha>0$. 
\begin{lem}
	For any $\alpha >0$, the equality
	\begin{equation}\label{lemma 2.3}
		\begin{split}
			\mathcal{L}(f^{\alpha}) = &
			\alpha\Bigl(\alpha+\frac{p}{2}-2\Bigr)f^{\alpha+\frac{p}{2}-3}|\nabla f|^2
			+ 2\alpha f^{\alpha+\frac{p}{2}-2}\Bigl(| \operatorname{Hess} \omega|^2 + \operatorname{Ric}(\nabla \omega,\nabla \omega)\Bigr) \\[2pt]
			& + \alpha(p-2)(\alpha-1)f^{\alpha+\frac{p}{2}-4}\langle\nabla f,\nabla \omega\rangle^2
			+ 2\alpha f^{\alpha-1}\langle\nabla\Delta_p \omega,\nabla \omega\rangle
		\end{split}
	\end{equation}
	holds pointwise in $\{x:f(x)>0\}$.
\end{lem}


\section{Estimates for linearization operator of $p$-Laplacian}\label{pr for linear p-laplace}
In this section, we aim to derive  some differential inequalities for $\mathcal L(f^\alpha)$. As noted in the introduction, equations \eqref{equ1 for omega}, \eqref{equ2 for omega} and \eqref{equ3 for omega} should be treated separately. The main lemmas in this section are 
\begin{lem}\label{estimates for b neq 0}
		Let $(M^{n},g)$ be a complete Riemannian manifold satisfying $\operatorname{Ric}(M)\ge -(n-1)K g$ for some constant $K\ge 0$.  Assume $u$ is a positive solution of \eqref{main equ} for $b\neq 0$. Set $f=|\nabla \omega|^{2}$, $c=1+\frac{1}{b(p-1)}$,  and $a_{1}=\left|cp-\frac{2c(p-1)}{n-1}\right|$.
			
	\noindent {\rm(i).}	If   $a,n,p,q,r$ and $\gamma$ satisfy
	\begin{equation*}
	a\left(\frac{n+1}{n-1}\gamma(p-1)-r-q\right)\ge 0,
	\end{equation*}
 then there exists some $\alpha_{1}>0$ depending on $n,p,q,r,\gamma$ such that for any $\alpha\ge \alpha_{1}$, the following inequality holds
	\[\mathcal{L} (f^{\alpha})\geq\frac{2\alpha c^{2}}{n-1}\,f^{\alpha+\frac{p}{2}}-2\alpha(n-1)Kf^{\alpha+\frac{p}{2}-1}-a_{1}\alpha f^{\alpha+\frac{p}{2}-\frac{3}{2}}|\nabla f|.\]
    \noindent{\rm(ii).}  If for all $a\in \BR$,  $n,p,q,r$ and $\gamma$ satisfy 
    \begin{equation*}
    	\gamma(p-1)<q+r<\frac{n+3}{n-1}\gamma(p-1),
    \end{equation*}
      then there exists some $\alpha_{2}>0$ depending on $n,p,q,r,\gamma$ such that for any $\alpha\ge \alpha_{2}$, the following inequality holds
     \begin{equation*}
     	 \mathcal{L} \left(f^{\alpha}\right)	\geq	
     	2\alpha \sigma_{1} f^{\alpha+\frac{p}{2}}
     	-2\alpha(n-1)Kf^{\alpha+\frac{p}{2}-1}-a_{1}\alpha f^{\alpha+\frac{p}{2}-\frac{3}{2}}|\nabla f|,
     \end{equation*}
     where
     $\sigma_{1}=\sigma_{1}(n,p,q,r,\gamma)$ is some positive constant.
\end{lem}

\begin{lem}\label{estimates for b=0}
	Let $(M^{n},g)$ be a complete Riemannian manifold satisfying $\operatorname{Ric}(M)\ge -(n-1)K g$ for some constant $K\ge 0$.  Assume $u$ is a positive solution of \eqref{main equ} for $b=0$, i.e. $\gamma=\frac{1}{p-1}$. Set $f=|\nabla \omega|^{2}$   and $a_{2}=\left|p(p-1)-\frac{2(p-1)^{2}}{n-1}\right|$.
	
	\noindent {\rm(i).}	If   $a,n,p,q,r$ and $\gamma$ satisfy
	\begin{equation*}
		a\left(\frac{n+1}{n-1}-r-q\right)\ge 0,
	\end{equation*}
	 then there exists some $\alpha_{3}>0$ depending on $n,p,q,r,\gamma$ such that for any $\alpha\ge \alpha_{3}$, the following inequality holds
	\[\mathcal{L} (f^{\alpha})\geq\frac{2\alpha (p-1)^{2}}{n-1}\,f^{\alpha+\frac{p}{2}}-2\alpha(n-1)Kf^{\alpha+\frac{p}{2}-1}-a_{2}\alpha f^{\alpha+\frac{p}{2}-\frac{3}{2}}|\nabla f|.\]
	\noindent{\rm(ii).}  If for all $a\in \BR$,  $n,p,q,r$ and $\gamma$ satisfy 
	\begin{equation*}
	1<q+r<\frac{n+3}{n-1}\,,
	\end{equation*}
	then there exists some $\alpha_{4}>0$ depending on $n,p,q,r,\gamma$ such that for any $\alpha\ge \alpha_{4}$, the following inequality holds
	\begin{equation*}
		\mathcal{L} \left(f^{\alpha}\right)	\geq	
		2\alpha (p-1)^{2} \sigma_{2} f^{\alpha+\frac{p}{2}}
		-2\alpha(n-1)Kf^{\alpha+\frac{p}{2}-1}-a_{2}\alpha f^{\alpha+\frac{p}{2}-\frac{3}{2}}|\nabla f|,
	\end{equation*}
	where
	$\sigma_{2}=\sigma_{2}(n,p,q,r,\gamma)$ is some positive constant.
\end{lem}
\begin{rmk}
    Although the cases $b>0$ and $b<0$ share the same conclusion and $\sigma_{1}$ is identical in both cases, as will be seen later, the derivation of the conclusion differs in some aspects. 
\end{rmk}
\begin{rmk}
	The explicit expressions for $\sigma_{1}$
	and $\sigma_{2}$ will be given in the proof in Section 3.2.
 Furthermore, their positivity is closely related to the second condition in the above lemmas.
\end{rmk}
\begin{rmk}
	For consistency with $\sigma_{1}$, we retain the dependence of $\sigma_{2}$ on $\gamma$ even though it was fixed in Lemma 3.2.
\end{rmk}
\subsection{Preliminary work}
 	We now make some necessary preparations before proving these lemmas.  Choose an orthonormal basis $\{e_1,e_2,\ldots, e_n\}$  of $TM$  on a domain with $f\neq 0$ such that $e_1=\frac{\nabla \omega}{|\nabla \omega|}$. We have $\omega_1 = f^{1/2}$ and
 \begin{align}\label{equ 3.1}
 	\omega_{11} = \frac{1}{2}f^{-1/2}f_1 = \frac{1}{2}f^{-1}\langle \nabla \omega,\nabla f\rangle .
 \end{align}
 
Rewrite $p$-Laplace operator under this set of frames.  It has such an expression (see \cite{KN,WZ} for reference)
 \begin{align}\label{newplalplcian}
 	\Delta_p \omega
 	=&f^{\frac{p}{2}-1}\left((p-1)\omega_{11}+\sum_{i=2}^n\omega_{ii}\right).
 \end{align}
 Notice that the following inequalities hold 
 \begin{gather}
 	|\nabla f|^2/f=4\sum_{i=1}^n \omega_{1i}^2 \ge 4 \omega_{11}^{2}, \label{equ 3.3}\\
 	|Hess\,\omega|^2 
 	\geq \omega_{11}^2 +
 	\sum_{i=2}^{n}\omega_{ii}^2
 	\geq \omega_{11}^{2} +\frac{1}{n-1}\left(\sum_{i=2}^{n}\omega_{ii}\right)^2,\label{equ 3.4}
 \end{gather}
 where  we have used  Cauchy-Schwarz's inequality in the second inequality of \eqref{equ 3.4}. \\
 \textbf{ Case 1:}  For  $b>0$, we derive from \eqref{equ1 for omega} and \eqref{newplalplcian} 
\begin{equation}\label{equ1 for omega under new frame}
	(p-1)\omega_{11}+\sum_{i=2}^{n}\omega_{ii}=cf+d_{1}e^{k\omega}f^{\frac{q}{2}-\frac{p}{2}+1}.
\end{equation}
Meanwhile, a straightforward calculation yields that
 \begin{align}\label{equ 3.6}
 	\langle\nabla\Delta_p \omega,\nabla \omega\rangle =  cpf^{\frac{p}{2} }\omega_{11}+d_{1}qe^{k\omega}f^{\frac{q}{2}}\omega_{11}+d_{1}ke^{k\omega}f^{1+\frac{q}{2}}.
 \end{align}
 Substituting \eqref{equ 3.1}, \eqref{equ 3.3}, \eqref{equ 3.4} and \eqref{equ 3.6} into  \eqref{lemma 2.3}, we obtain  
 \begin{align}\label{equ 3.7}
 	\begin{split}
 		\quad\frac{f^{2-\alpha-\frac{p}{2}}}{2\alpha} \mathcal{L} \left(f^{\alpha}\right)
 		\geq
 		&
 		(2\alpha-1)(p-1)\omega_{11}^{2}
 		+\frac{1}{n-1}\left(\sum_{i=2}^{n}\omega_{ii}\right)^2+ {\rm{Ric}}(\nabla \omega, \nabla \omega)
 		\\
 		&
 		+cpf\omega_{11}+d_{1}qe^{k\omega}f^{1-\frac{p}{2}+\frac{q}{2}}\omega_{11}+d_{1}ke^{k\omega}f^{2-\frac{p}{2}+\frac{q}{2}}.
 	\end{split}				
 \end{align}
We use \eqref{equ1 for omega under new frame} to get
 \begin{align}\label{equ 3.8}
 	\begin{split}
 			\frac{1}{n-1}\left(\sum_{i=2}^{n} \omega_{ii}\right)^2
 		=&   \frac{1}{n-1}\left(cf+d_{1}e^{k\omega}f^{\frac{q}{2}-\frac{p}{2}+1}-(p-1)\omega_{11}\right)^2\\
 		=&\frac{c^{2}f^{2}}{n-1}+\frac{d_{1}^{2}e^{2k\omega}f^{q-p+2}}{n-1}+\frac{(p-1)^{2}\omega_{11}^{2}}{n-1}+\frac{2cd_{1}e^{k\omega}f^{\frac{q}{2}-\frac{p}{2}+2}}{n-1}\\		
 		&-\frac{2c(p-1)f\omega_{11}}{n-1}-\frac{2d_{1}(p-1)e^{k\omega}f^{\frac{q}{2}-\frac{p}{2}+1}\omega_{11}}{n-1}.
 	\end{split}
 \end{align}
 Substituting  \eqref{equ 3.8} into \eqref{equ 3.7}  and using  ${\operatorname{Ric}}(\nabla \omega, \nabla \omega)\ge -(n-1)Kf$, we arrive at
\begin{align}\label{equ 3.9}
	\begin{split}
		\frac{f^{2-\alpha-\frac{p}{2}}}{2\alpha} \mathcal{L} \left(f^{\alpha}\right)
		\geq\;
		&
		\frac{c^{2}}{n-1}\,f^{2}
		+\frac{d_{1}^{2}}{n-1}\,e^{2k\omega}f^{q-p+2}+\left(cp-\frac{2c(p-1)}{n-1}\right)f\omega_{11}
		\\
		&+\left((p-1)(2\alpha-1)+\frac{(p-1)^{2}}{n-1}\right)\omega_{11}^2-(n-1)Kf	
		\\
		&
		+d_{1}\left(q-\frac{2(p-1)}{n-1}\right)e^{k\omega}f^{\frac{q}{2}-\frac{p}{2}+1}\omega_{11}+d_{1}\left(k+\frac{2c}{n-1}\right) e^{k\omega}f^{\frac{q}{2}-\frac{p}{2}+2}.
	\end{split}			
\end{align}
With the help of the inequality $x^{2}+2xy\ge -y^{2}$, we have
 \begin{align}
 	\label{equ 3.10}
 	\begin{split}
 		&\left((p-1)(2\alpha-1)+\frac{(p-1)^{2}}{n-1}\right)\omega_{11}^2+d_{1}\left(q-\frac{2(p-1)}{n-1}\right)e^{k\omega}f^{\frac{q}{2}-\frac{p}{2}+1}\omega_{11}	\\
 		\qquad	\geq&  
 		-\frac{d_{1}^{2}\left(q(n-1)-2(p-1)\right)^{2}}{4\left((2\alpha-1)(p-1)(n-1)^{2}+(p-1)^{2}(n-1)\right)}e^{2k\omega}f^{q-p+2}.
 	\end{split}
 \end{align}
A combination of \eqref{equ 3.9} and \eqref{equ 3.10} leads to
 \begin{align}\label{equ 3.11}
 	\begin{split}
 		\frac{f^{2-\alpha-\frac{p}{2}}}{2\alpha} \mathcal{L} \left(f^{\alpha}\right)
 		\geq\;
 		&
 		\frac{c^{2}}{n-1}\,f^{2}-(n-1)Kf+\left(cp-\frac{2c(p-1)}{n-1}\right)f\omega_{11}	
 		\\
 		&	+\mu_{1}d_{1}^{2}\,e^{2k\omega}f^{q-p+2}
 			+d_{1}\left(k+\frac{2c}{n-1}\right) e^{k\omega}f^{\frac{q}{2}-\frac{p}{2}+2},
 	\end{split}			
 \end{align}
 where $\mu_{1}$  is defined as
 \begin{equation}\label{parameter def1}	
 			\mu_{1}\triangleq\frac{1}{n-1}-\frac{\left(q(n-1)-2(p-1)\right)^{2}}{4\left((2\alpha-1)(p-1)(n-1)^{2}+(p-1)^{2}(n-1)\right)}.
 \end{equation}
 
We note that $\mu_{1}$ depends only on $n,p,q$ and $\alpha$, and that we can choose $\alpha$ large enough to guarantee the positivity of $\mu_{1}$. Ultimately,  we substitute the inequality
\begin{equation*}
	\left(cp-\frac{2c(p-1)}{n-1}\right)f\omega_{11}\ge -\frac{a_{1}}{2}f^{\frac{1}{2}}|\nabla f|
\end{equation*}
into \eqref{equ 3.11} and get
\begin{align}\label{estimate1 for b>0}
	\begin{split}
		\frac{f^{2-\alpha-\frac{p}{2}}}{2\alpha} \mathcal{L} \left(f^{\alpha}\right)
		\geq\;
		&
		\frac{c^{2}}{n-1}\,f^{2}-(n-1)Kf-\frac{a_{1}}{2}f^{\frac{1}{2}}|\nabla f|
		\\
		&	+\mu_{1}d_{1}^{2}\,e^{2k\omega}f^{q-p+2}
		+d_{1}\left(k+\frac{2c}{n-1}\right) e^{k\omega}f^{\frac{q}{2}-\frac{p}{2}+2}.
	\end{split}			
\end{align}
 \textbf{Case 2:} For $b<0$, it is actually a modification of the above statement. In this situation, we only need to replace $d_{1}$ by $-d_{2}$ in the aforementioned formulas and 
 proceed in a similar manner to obtain 
 \begin{align}\label{equ 3.14}
 	\begin{split}
 		\frac{f^{2-\alpha-\frac{p}{2}}}{2\alpha} \mathcal{L} \left(f^{\alpha}\right)
 		\geq\;
 		&
 		\frac{c^{2}}{n-1}\,f^{2}
 		+\frac{d_{2}^{2}}{n-1}\,e^{2k\omega}f^{q-p+2}+\left(cp-\frac{2c(p-1)}{n-1}\right)f\omega_{11}
 		\\
 		&+\left((p-1)(2\alpha-1)+\frac{(p-1)^{2}}{n-1}\right)\omega_{11}^2-(n-1)Kf	
 		\\
 		&
 		-d_{2}\left(q-\frac{2(p-1)}{n-1}\right)e^{k\omega}f^{\frac{q}{2}-\frac{p}{2}+1}\omega_{11}-d_{2}\left(k+\frac{2c}{n-1}\right) e^{k\omega}f^{\frac{q}{2}-\frac{p}{2}+2}.
 	\end{split}			
 \end{align}
Analogously, substituting
  \begin{align*}
 	\begin{split}
 		&\left((p-1)(2\alpha-1)+\frac{(p-1)^{2}}{n-1}\right)\omega_{11}^2-d_{2}\left(q-\frac{2(p-1)}{n-1}\right)e^{k\omega}f^{\frac{q}{2}-\frac{p}{2}+1}\omega_{11}	\\
 		\qquad	\geq&  
 		-\frac{d_{2}^{2}\left(q(n-1)-2(p-1)\right)^{2}}{4\left((2\alpha-1)(p-1)(n-1)^{2}+(p-1)^{2}(n-1)\right)}e^{2k\omega}f^{q-p+2}
 	\end{split}
 \end{align*}
into \eqref{equ 3.14} yields that
\begin{align}\label{estimate1 for b<0}
	\begin{split}
		\frac{f^{2-\alpha-\frac{p}{2}}}{2\alpha} \mathcal{L} \left(f^{\alpha}\right)
		\geq\;
		&
		\frac{c^{2}}{n-1}\,f^{2}-(n-1)Kf-\frac{a_{1}}{2}f^{\frac{1}{2}}|\nabla f|
		\\
		&	+\mu_{1}d_{2}^{2}\,e^{2k\omega}f^{q-p+2}
		-d_{2}\left(k+\frac{2c}{n-1}\right) e^{k\omega}f^{\frac{q}{2}-\frac{p}{2}+2}.
	\end{split}			
\end{align}
\textbf{Case 3:} For $b=0$, in contrast to \textbf{Case 1}, it follows from \eqref{equ2 for omega} that
 \begin{equation}\label{equ3 for omega  under new frame}
	(p-1)\omega_{11}+\sum_{i=2}^n\omega_{ii}=-(p-1)f-a(p-1)^{q}e^{(p-1)(r+q-1)\omega}f^{\frac{q}{2}-\frac{p}{2}+1},
 \end{equation}
  \begin{equation}\label{equ 3.17}
 	\begin{split}
 	\langle\nabla\Delta_p \omega,\nabla \omega\rangle=
 		&
 		-p(p-1)f^{\frac{p}{2}}\omega_{11}-aq(p-1)^{q}e^{(p-1)(r+q-1)\omega}f^{\frac{q}{2}}\omega_{11}\\
 		&
 		-a(p-1)^{q+1}(r+q-1)e^{(p-1)(r+q-1)\omega}f^{\frac{q}{2}+1},
 	\end{split}				
 \end{equation}
 and
\begin{equation}\label{equ 3.18}
	\begin{split}
		\frac{1}{n-1}\left(\sum_{i=2}^{n} \omega_{ii}\right)^2
		= & \frac{(p-1)^{2}f^{2}}{n-1}
		+ \frac{a^{2}(p-1)^{2q}e^{2(p-1)(r+q-1)\omega}f^{q-p+2}}{n-1} \\
		& + \frac{(p-1)^{2}\omega_{11}^{2}}{n-1}
		+ \frac{2(p-1)^{2}f\omega_{11}}{n-1} \\
		& + \frac{2a(p-1)^{q+1}e^{(p-1)(r+q-1)\omega}f^{\frac{q}{2}-\frac{p}{2}+2}}{n-1} \\
		& + \frac{2a(p-1)^{q+1}e^{(p-1)(r+q-1)\omega}f^{\frac{q}{2}-\frac{p}{2}+1}\omega_{11}}{n-1}\,.
	\end{split}
\end{equation}
Using the same argument, from \eqref{equ3 for omega  under new frame}, \eqref{equ 3.17}, \eqref{equ 3.18} and \eqref{lemma 2.3}, we readily get
\begin{equation}\label{equ 3.27}
	\begin{split}
		\frac{f^{2-\alpha-\frac{p}{2}}}{2\alpha} \mathcal{L}(f^{\alpha})
		\geq\;
		& \frac{(p-1)^{2}}{n-1}\,f^{2}
		- (n-1)Kf
		+ \frac{a^{2}(p-1)^{2q}e^{2(p-1)(r+q-1)\omega}f^{q-p+2}}{n-1} \\
		& + \left((p-1)(2\alpha-1)+\frac{(p-1)^{2}}{n-1}\right)\omega_{11}^2
		+ \left(\frac{2(p-1)^{2}}{n-1}-p(p-1)\right)f\omega_{11} \\
		& + \left(\frac{2a(p-1)^{q+1}}{n-1}-aq(p-1)^{q}\right)e^{(p-1)(r+q-1)\omega}f^{\frac{q}{2}-\frac{p}{2}+1}\omega_{11} \\
		& + \left(\frac{2a(p-1)^{q+1}}{n-1}-a(r+q-1)(p-1)^{q+1}\right)e^{(p-1)(r+q-1)\omega}f^{\frac{q}{2}-\frac{p}{2}+2}.
	\end{split}
\end{equation}
Substituting  inequalities
\begin{align*}
	\begin{split}
		&\left((p-1)(2\alpha-1)+\frac{(p-1)^{2}}{n-1}\right)\omega_{11}^2 \\
		&\qquad + a(p-1)^{q}\left(\frac{2(p-1)}{n-1}-q\right)e^{(p-1)(r+q-1)\omega}f^{\frac{q}{2}-\frac{p}{2}+1}\omega_{11} \\
		&\qquad \geq 
		-\frac{a^{2}(p-1)^{2q}\left(q(n-1)-2(p-1)\right)^{2}}{4\left((2\alpha-1)(p-1)(n-1)^{2}+(p-1)^{2}(n-1)\right)}e^{2(p-1)(r+q-1)\omega}f^{q-p+2}
	\end{split}
\end{align*}
and
\begin{equation*}
	\left(\frac{2(p-1)^{2}}{n-1}-p(p-1)\right)f\omega_{11}\ge -\frac{a_{2}}{2}f^{\frac{1}{2}}|\nabla f|
\end{equation*}
into \eqref{equ 3.27}, we finally obtain 
 \begin{align}\label{estimate1 for b=0}
	\begin{split}
		\frac{f^{2-\alpha-\frac{p}{2}}}{2\alpha} \mathcal{L} \left(f^{\alpha}\right)
		\geq\;
		&
		\frac{(p-1)^{2}}{n-1}\,f^{2}
		-(n-1)Kf-\frac{a_{2}}{2}f^{\frac{1}{2}}|\nabla f|\\	
		&+a^{2}(p-1)^{2q}\mu_{1}e^{2(p-1)(r+q-1)\omega}f^{q-p+2}\\
			&+a(p-1)^{q+1}\left(\frac{2}{n-1}-(r+q-1)\right)e^{(p-1)(r+q-1)\omega}f^{\frac{q}{2}-\frac{p}{2}+2}\,.
	\end{split}			
\end{align} 

\subsection{Proof of Lemmas 3.1 and 3.2} Now we further discuss the three cases in the previous section and prove these lemmas. Subcases 1.1 and 1.2 treat 
$b>0$, while $b<0$ is covered by Subcases 2.1 and 2.2, and $b=0$ falls under Subcases 3.1 and 3.2.
\textbf{Subcase 1.1:} Suppose
\begin{equation*}
       a\left(\frac{n+1}{n-1}\gamma(p-1)-r-q\right)\ge 0.
\end{equation*} 
By the definitions of $d_{1},k,c$, and $s$, we obtain
\begin{align}\label{calculation in subcase1.1}
   \begin{split}
   		d_{1}\left(k+\frac{2c}{n-1}\right)&=a b^{s}\gamma^{-q-s}(p-1)^{p-1-q}\left(\frac{n+1}{n-1}-\frac{s+q}{p-1}+\frac{2}{n-1}\cdot\frac{1}{b(p-1)}\right)\\
   	&=ab^{s}\gamma^{-q-s}(p-1)^{p-1-q}\left(\frac{n+1}{n-1}-\frac{r+q-1}{b(p-1)}+\frac{2}{n-1}\cdot\frac{1}{b(p-1)}\right)\\
   	&= ab^{s-1}\gamma^{-q-s}(p-1)^{p-q-2}\left(\frac{n+1}{n-1}b(p-1)+\frac{n+1}{n-1}-r-q\right)\\
   	&=ab^{s-1}\gamma^{-q-s}(p-1)^{p-q-2}\left(\frac{n+1}{n-1}\gamma(p-1)-r-q\right),
   \end{split}
\end{align}
where we have used  $b(p-1)+1=\gamma(p-1)$ in the last equality.
Since quantities $b, \gamma$ and $p-1$ are all positive, \eqref{calculation in subcase1.1} implies
\begin{equation*}
		d_{1}\left(k+\frac{2c}{n-1}\right)\ge 0.
\end{equation*}
Besides, we get from \eqref{parameter def1} 
\begin{equation*}
	\lim\limits_{\alpha\to \infty}\mu_{1}=\frac{1}{n-1}>0.
\end{equation*}
Thus we can select $\alpha_{1}=\alpha_{1}(n,p,q,r,\gamma)\ge 3/2$ to ensure $\mu_{1}>0$ for any $\alpha\ge \alpha_{1}$.
By discarding the last two nonnegative terms in \eqref{estimate1 for b>0}, we arrive at 
\begin{equation*}	
		\frac{f^{2-\alpha-\frac{p}{2}}}{2\alpha} \mathcal{L} \left(f^{\alpha}\right) \geq \frac{c^{2}}{n-1}\,f^{2}-(n-1)Kf-\frac{a_{1}}{2}f^{\frac{1}{2}}|\nabla f|.		
\end{equation*}
\textbf{Subcase 1.2:} Suppose
\begin{equation*}
	\gamma(p-1)<q+r<\frac{n+3}{n-1}\gamma(p-1).
\end{equation*}
We first claim that this condition is equivalent to 
\begin{equation}\label{def of A0}
	A_{0}\coloneqq \frac{c^{2}}{n-1}-\frac{n-1}{4}\left(k+\frac{2c}{n-1}\right)^{2}>0.
\end{equation}
By solving \eqref{def of A0}, we have
 \begin{equation}\label{equ 3.23}
	\left\{\begin{matrix}
		\begin{aligned}
			k&> 0,\\
			k&+\frac{4c}{n-1}<0,
		\end{aligned}	
	\end{matrix}\right.
	\quad  or \quad
	\left\{\begin{matrix}
		\begin{aligned}
			k&< 0,\\
			k&+\frac{4c}{n-1}>0.
		\end{aligned}	
	\end{matrix}\right.
\end{equation}
Insert the expression of $k$ and $c$ into \eqref{equ 3.23}, the first group of inequalities become
\begin{gather}\label{1st inequ for b>0}
	\begin{cases}
		1-\frac{s+q}{(p-1)}>0,\\
		\frac{n+3}{n-1}-\frac{s+q}{(p-1)}+\frac{4}{b(p-1)(n-1)}<0.
	\end{cases}
\end{gather}

The same argument as in \eqref{calculation in subcase1.1} shows that \eqref{1st inequ for b>0} admits no solution when $\gamma>\frac{1}{p-1}$, while we can derive the desired condition from the second group of inequalities. Using the inequality $x^{2}+2xy\ge -y^{2}$ again, we have
 \begin{align*}
 	\begin{split}
 			\mu_{1}d_{1}^{2}\,e^{2k\omega}f^{q-p+2}
 		+d_{1}\left(k+\frac{2c}{n-1}\right) e^{k\omega}f^{\frac{q}{2}-\frac{p}{2}+2}\ge -\frac{\left(k+\frac{2c}{n-1}\right)^{2}}{4\mu_{1}}f^{2}.
 	\end{split}
 \end{align*}
 Combining the above formula and \eqref{estimate1 for b>0}, it yields
 \begin{equation*}
 		\frac{f^{2-\alpha-\frac{p}{2}}}{2\alpha} \mathcal{L} \left(f^{\alpha}\right)	\geq	
	  \left(\frac{c^{2}}{n-1}-\frac{\left(k+\frac{2c}{n-1}\right)^{2}}{4\mu_{1}}\right)\,f^{2}-(n-1)Kf-\frac{a_{1}}{2}f^{\frac{1}{2}}|\nabla f|.		
\end{equation*}
Denote  
\begin{equation}\label{def of sigma1}
	\sigma_{1}\coloneqq \frac{c^{2}}{n-1}-\frac{\left(k+\frac{2c}{n-1}\right)^{2}}{4\mu_{1}}.
\end{equation}
We conclude from \eqref{parameter def1}, \eqref{def of A0} and \eqref{def of sigma1} that
\begin{equation}\label{key}
     \sigma_{1}\to A_{0}, \qquad \text{as}\; \alpha \to \infty.
\end{equation}
As a consequence, we can choose a constant $\alpha_{2}\ge \frac{3}{2}$ depending on $n,p,q,r$ and $\gamma$ such that $\sigma_{1}>0$ for any $\alpha\ge \alpha_{2}$. Finally, we obtain
 \begin{equation*}
	\frac{f^{2-\alpha-\frac{p}{2}}}{2\alpha} \mathcal{L} \left(f^{\alpha}\right)	\geq	
	\sigma_{1}f^{2}-(n-1)Kf-\frac{a_{1}}{2}f^{\frac{1}{2}}|\nabla f|.		
\end{equation*}
\textbf{Subcase 2.1:} Suppose also 
\begin{equation*}
	a\left(\frac{n+1}{n-1}\gamma(p-1)-r-q\right)\ge 0.
\end{equation*} 
Similar to Subcase 1.1 with  a minor adaptation, we use $d_{2}$ instead and obtain
\begin{equation}\label{calculation in subcase2.1}
	\begin{split}
		d_{2}\left(k+\frac{2c}{n-1}\right)=-a(-b)^{s-1}\gamma^{-q-s}(p-1)^{p-q-2}\left(\frac{n+1}{n-1}\gamma(p-1)-r-q\right).
	\end{split}
\end{equation}
Due to $b<0$, this immediately suggests
\begin{equation*}
	-d_{2}\left(k+\frac{2c}{n-1}\right)\ge 0.
\end{equation*}
Then we also select $\alpha_{1}$ and make use of \eqref{estimate1 for b<0} to derive
\begin{equation*}	
	\frac{f^{2-\alpha-\frac{p}{2}}}{2\alpha} \mathcal{L} \left(f^{\alpha}\right) \geq \frac{c^{2}}{n-1}\,f^{2}-(n-1)Kf-\frac{a_{1}}{2}f^{\frac{1}{2}}|\nabla f|.		
\end{equation*}
\textbf{Subcase 2.2:} The conclusion is identical to that in Subcase 1.2. The only difference in discussion is that we use \eqref{estimate1 for b<0} and the following inequality instead
\begin{equation*}
		\mu_{1}d_{2}^{2}\,e^{2k\omega}f^{q-p+2}
		-d_{2}\left(k+\frac{2c}{n-1}\right) e^{k\omega}f^{\frac{q}{2}-\frac{p}{2}+2}\ge -\frac{\left(k+\frac{2c}{n-1}\right)^{2}}{4\mu_{1}}f^{2}.
\end{equation*}
The above four statements complete the proof of Lemma 3.1.\qed\\
\textbf{Subcase 3.1:} Suppose 
\begin{equation*}
	a\left(\frac{n+1}{n-1}-r-q\right)\ge 0.
\end{equation*}
Similar to Subcase 1.1, we also choose some $\alpha_{3}\ge 3/2$ to guarantee the positivity of $\mu_{1}$ for any $\alpha\ge \alpha_{3}$ and neglect the last two terms in \eqref{estimate1 for b=0}. This leads to
 \begin{equation*}
		\frac{f^{2-\alpha-\frac{p}{2}}}{2\alpha} \mathcal{L} \left(f^{\alpha}\right)
		\geq\;
		\frac{(p-1)^{2}}{n-1}\,f^{2}
		-(n-1)Kf-\frac{a_{2}}{2}f^{\frac{1}{2}}|\nabla f|.
\end{equation*}
\textbf{Subcase 3.2:} Suppose
	\begin{equation*}
	1<q+r<\frac{n+3}{n-1}\,.
\end{equation*}
A straightforward calculation shows that  it is equivalent to 
\begin{equation}\label{def of B0}
	B_{0}\coloneqq \frac{1}{n-1}-\frac{n-1}{4}\left(\frac{n+1}{n-1}-r-q\right)^{2}>0.
\end{equation}
By applying the inequality
\begin{align*}
	& a^{2}(p-1)^{2q}\mu_{1}e^{2(p-1)(r+q-1)\omega}f^{q-p+2} \\
	& \quad + a(p-1)^{q+1}\left(\frac{2}{n-1}-(r+q-1)\right)e^{(p-1)(r+q-1)\omega}f^{\frac{q}{2}-\frac{p}{2}+2} \\
	& \quad \ge -\frac{(p-1)^{2}}{4\mu_{1}}\left(\frac{n+1}{n-1}-r-q\right)^{2}.
\end{align*}
to \eqref{estimate1 for b=0}, we get
\begin{equation*}
	\frac{f^{2-\alpha-\frac{p}{2}}}{2\alpha} \mathcal{L} \left(f^{\alpha}\right)	\geq	
	(p-1)^{2}\sigma_{2}\,f^{2}-(n-1)Kf-\frac{a_{1}}{2}f^{\frac{1}{2}}|\nabla f|,		
\end{equation*}
where 
\begin{equation}\label{def of sigma2}
	\sigma_{2}\coloneqq \frac{1}{n-1}-\frac{1}{4\mu_{1}}\left(\frac{n+1}{n-1}-r-q\right)^{2}.
\end{equation}
Owing to \eqref{parameter def1}, \eqref{def of B0} and \eqref{def of sigma2}, there holds
\begin{equation}\label{equ 3.29}
	\sigma_{2}\to B_{0}, \qquad \text{as}\; \alpha \to \infty.
\end{equation}

Therefore we can choose a constant $\alpha_{4}>0$ depending on $n,p,q,r$ and $\gamma$ to ensure the positivity of $\sigma_{2}$ for any $\alpha\ge \alpha_{4}$.  This ends the proof of Lemma 3.2. \qed

 \section{Local gradient estimates of $|\nabla \omega|^{2}$} \label{standard section}
 In this section, we prove some Cheng-Yau type gradient estimates. The procedure consists of three steps. We first derive an integral inequality for $f$ by using the two lemmas in Section 3. Then we prove the $L^{\theta}$ bound of $f$ on a geodesic ball with radius $3R/4$, which is fundamental for the iteration. At last, we carry out the Nash-Moser iteration process to gain the  gradient estimate on some geodesic ball with radius $R/2$. 
 \subsection{Integral inequality}
  We aim to derive an integral estimate on some geodesic ball $B(o,R)\subset M$.   Since the differential inequalities in Lemmas \ref{estimates for b neq 0} and \ref{estimates for b=0} share the same structure and the conditions on $a,p,q,r$ and $\gamma$ coincide, we can take them into consideration uniformly. For notational convenience, we collect some hypotheses in Section 3.
  \begin{gather*}\label{conditions in Lemmas}
  	a\left(\frac{n+1}{n-1}\gamma(p-1)-r-q\right)\ge 0. \;\tag{I} \\
  	a\left(\frac{n+1}{n-1}\gamma(p-1)-r-q\right)<0  \;\; \text{and} \;\;	\gamma(p-1)<q+r<\frac{n+3}{n-1}\gamma(p-1).\;  \tag{II}\\  	
  \end{gather*}
  Now we set 

%
\begin{align*}
	& \sigma \triangleq \left\{
	\begin{array}{lll}
		\frac{c^{2}}{n-1}, & \text{if (I) holds with} & \gamma\neq 1/(p-1); \\[0.6em]
		\sigma_{1},        & \text{if (II) holds with} & \gamma\neq 1/(p-1); \\[0.6em]
		\frac{(p-1)^{2}}{n-1}, & \text{if (I) holds with} & \gamma= 1/(p-1); \\[0.6em]
		\sigma_{2},        & \text{if (II) holds with} & \gamma= 1/(p-1),
	\end{array}
	\right. \\[1em]
	& \alpha_{0} \triangleq \left\{
	\begin{array}{lll}
		\alpha_{1}, & \text{if (I) holds with} & \gamma\neq 1/(p-1); \\[0.6em]
		\alpha_{2}, & \text{if (II) holds with} & \gamma\neq 1/(p-1); \\[0.6em]
		\alpha_{3}, & \text{if (I) holds with} & \gamma= 1/(p-1); \\[0.6em]
		\alpha_{4}, & \text{if (II) holds with} & \gamma= 1/(p-1),
	\end{array}
	\right. 
	\intertext{and}
	& a_{3} \triangleq \begin{cases}
		a_{1}, & \text{if } \gamma \neq \frac{1}{p-1}; \\
		a_{2}, & \text{if } \gamma = \frac{1}{p-1}.
	\end{cases}
\end{align*}
Rewrite in terms of the above notations to get
 \begin{equation*}\label{uniform differential inequality}
 	\mathcal{L} (f^{\alpha})\geq  2\alpha\sigma f^{2}-2\alpha(n-1)Kf^{\alpha+\frac{p}{2}-1}-a_{3}\alpha f^{\alpha+\frac{p}{2}-\frac{3}{2}}|\nabla f|.
 \end{equation*}

Since the above formula is valid for any $\alpha \ge \alpha_{0}$, for the sake of convenience, we fix $\alpha=\alpha_{0}$ in the following part and derive
 \begin{equation}\label{lemma for integral}
 	\mathcal{L} (f^{\alpha_{0}})\geq  2\alpha_{0}\sigma f^{2}-2\alpha_{0}(n-1)Kf^{\alpha_{0}+\frac{p}{2}-1}-a_{3}\alpha_{0} f^{\alpha_{0}+\frac{p}{2}-\frac{3}{2}}|\nabla f|.
 \end{equation}
 
The procedure of obtaining integral estimates from \eqref{lemma for integral} is a standard one. In what follows, let $c_{i}\; (i=1,2,\cdots)$ be some positive constants which depend on $n,p,q,r,\gamma$ and whose values vary from line to line. We follow the argument in \cite{guo2025gradientestimatesdoublynonlinear}. Multiplying both sides of \eqref{lemma for integral} by  $\psi=  f_{\epsilon}^{t}\,\eta^2$,
 where $\eta\in C^{\infty}_0(\Omega,\BR)$ is a nonnegative cut-off function, $t>1$ is to be fixed later and $f_\epsilon=(f-\epsilon)^+$ for some $\epsilon>0$,  and integrating  over the region $\Omega= B(o,R)\subset M$, we get
 \begin{subequations}\label{equ 4.2}
 	\begin{align}	
 		&-\int_{\Omega} \alpha_{0} tf^{\alpha_{0}+\frac{p}{2}-2}f^{t-1}_{\epsilon}|\nabla f|^2\eta^2
 		+
 		\alpha_{0} t(p-2)f^{\alpha_{0}+\frac{p}{2}-3}f^{t-1}_\epsilon \langle \nabla f,\nabla \omega\rangle^{2}
 		\eta^{2}\notag
 		\\
 		&-\int_{\Omega} 2\alpha_{0}\eta f^{\alpha_{0}+\frac{p}{2}-2}f^{t}_\epsilon \langle \nabla f,\nabla\eta \rangle +2\alpha_{0}\eta(p-2)f^{\alpha_{0}+\frac{p}{2}-3}f^{t}_\epsilon \langle \nabla f,\nabla \omega\rangle \langle  \nabla \omega,  \nabla\eta\rangle \tag{4.2}  \\ 
 		\geq & 2\alpha_{0}\sigma\int_{\Omega} f^{\alpha_{0}+\frac{p}{2} }f^{t}_{\epsilon}\eta^2  -2\alpha_{0}(n-1)K\int_{\Omega} f^{\alpha_{0}+\frac{p}{2} -1}f^{t}_\epsilon\eta^2- a_3\alpha_{0}\int_{\Omega} f^{\alpha_{0}+\frac{p}{2}-\frac{3}{2} }f^{t}_\epsilon|\nabla f|\eta^2. \notag
 	\end{align}
 \end{subequations}		
 It is readily seen that
 \begin{equation}\label{equ 4.3}
 	f^{t-1}_\epsilon |\nabla f|^2 +(p-2)f^{t-1}_\epsilon f^{-1}\langle\nabla f,\nabla \omega\rangle^2\geq c_{1} f^{t-1}_\epsilon|\nabla f|^2,
 \end{equation}
 and
 \begin{equation}\label{equ 4.4}
 	f^{t}_\epsilon\langle\nabla f,\nabla\eta\rangle+ (p-2)f^{t}_\epsilon f^{-1}\langle\nabla f,\nabla \omega\rangle\langle \nabla \omega,  \nabla\eta\rangle \geq -(p+1)  f^{t}_\epsilon|\nabla f||\nabla\eta|,
 \end{equation}	
 where\, $c_{1}=\min\left\{1,p-1\right\}$. As a direct consequence, there hold 		
 \begin{align}\label{equ 4.5}
 	\begin{split}
 		-\int_{\Omega} \alpha_{0} tf^{\alpha_{0}+\frac{p}{2}-2}f^{t-1}_{\epsilon}|\nabla f|^2\eta^2
 		&+
 		\alpha_{0} t(p-2)f^{\alpha_{0}+\frac{p}{2}-3}f^{t-1}_\epsilon \langle \nabla f,\nabla \omega\rangle^{2}
 		\eta^{2} \\ 
 		&\le 	-\int_{\Omega} \alpha_{0} t\, c_{1} f^{\alpha_{0}+\frac{p}{2}-2} f^{t-1}_{\epsilon} \eta^{2} 
 		|\nabla f|^{2},
 	\end{split}
 \end{align}
 and
 \begin{align}\label{equ 4.6}
 	\begin{split}
 		-\int_{\Omega} 2\alpha_{0}\eta f^{\alpha_{0}+\frac{p}{2}-2}f^{t}_\epsilon \langle \nabla f,\nabla\eta \rangle &+2\alpha_{0}\eta(p-2)f^{\alpha_{0}+\frac{p}{2}-3}f^{t}_\epsilon \langle \nabla f,\nabla \omega\rangle \langle  \nabla \omega,  \nabla\eta\rangle \\
 		&\le 	\int_{\Omega} 2(p+1) \alpha_{0} \eta  f^{\alpha_{0}+\frac{p}{2}-2} f^{t}_{\epsilon} \eta
 		|\nabla f| |\nabla \eta|.
 	\end{split}
 \end{align}
 Substitute \eqref{equ 4.5} and \eqref{equ 4.6} into \eqref{equ 4.2}, divide both sides by $\alpha_{0}$ and let $\epsilon$ tend to  zero, a straightforward computation yields
 \begin{align}\label{equ 4.7}
 	\begin{split}
 		&2\sigma\int_{\Omega} f^{\alpha_{0}+\frac{p}{2}+t}\eta^2
 		+
 		c_{1}  t\int_{\Omega} f^{\alpha_{0}+\frac{p}{2}+t-3}|\nabla f|^2\eta^2\\
 		\leq &
 		2(n-1) K\int_{\Omega} f^{\alpha_{0}+\frac{p}{2}+t-1}\eta^2
 		+ a_3 \int_{\Omega} f^{\alpha_{0}+\frac{p-3}{2}+t }|\nabla f|\eta^2
 		\\
 		&
 		+2 (p+1)\int_{\Omega}  f^{\alpha_{0}+\frac{p}{2}+t-2}|\nabla f||\nabla\eta|\eta.
 	\end{split}
 \end{align}
By Cauchy-Schwarz's inequality, we have 
 \begin{equation}\label{equ 4.8}
 	a_3 f^{\alpha_{0}+\frac{p-3}{2}+t }|\nabla f|\eta^2\leq
 	\frac{c_{1}t}{4}    f^{\alpha_{0}+\frac{p}{2}+t-3}|\nabla f|^2\eta^2
 	+\frac{ a_3^2}{c_{1}t} f^{\alpha_{0}+\frac{p}{2}+t}\eta^2
 \end{equation}
 and
 \begin{equation}\label{equ 4.9}
 	2(p+1)f^{\alpha_{0}+\frac{p}{2}+t-2}|\nabla f||\nabla\eta|\eta\leq
 	\frac{c_{1}t}{4}    f^{\alpha_{0}+\frac{p}{2}+t-3}|\nabla f|^2\eta^2
 	+\frac{4(p+1)^2 }{c_{1}t} f^{\alpha_{0}+\frac{p}{2}+t-1}|\nabla \eta|^2.
 \end{equation}
 Choose $t$ large enough such that
 \begin{equation}\label{equ 4.10}
 	\frac{a_3^2}{c_{1}t}\leq  \sigma.
 \end{equation}
 Combining \eqref{equ 4.7}, \eqref{equ 4.8}, \eqref{equ 4.9} and \eqref{equ 4.10} yields
 \begin{align}
 	\label{equ 4.11}
 	\begin{split}
 		& \sigma\int_{\Omega} f^{\alpha_{0}+\frac{p}{2}+t}\eta^2
 		+
 		\frac{c_{1}  t}{2}\int_{\Omega} f^{\alpha_{0}+\frac{p}{2}+t-3}|\nabla f|^2\eta^2 \\
 		\leq  &
 		2(n-1) K\int_{\Omega} f^{\alpha_{0}+\frac{p}{2}+t-1}\eta^2
 		+\frac{4(p+1)^2 }{c_{1}t}  \int_{\Omega} f^{\alpha_{0}+\frac{p}{2}+t-1}|\nabla \eta|^2.
 	\end{split}
 \end{align}
 Notice that 
 \begin{align}\nonumber
 	\begin{split}
 		\left|\nabla \left(f^{\frac{\alpha_{0}+t-1}{2}+\frac{p}{4} }\eta \right)\right|^2\leq & 2\left|\nabla f^{\frac{\alpha_{0}+t-1}{2}+\frac{p}{4} }\right|^2\eta^2 +2f^{\alpha_{0}+t-1+\frac{p}{2}}|\nabla\eta|^2
 		\\
 		=&\frac{(2\alpha_{0}+2t+p-2)^2}{8}f^{\alpha_{0}+t+\frac{p}{2}-3}|\nabla f |^2\eta^2 +2f^{\alpha_{0}+t-1+\frac{p}{2}}|\nabla\eta|^2 .
 	\end{split}
 \end{align}
 We immediately get
 \begin{align}\label{equ 4.12}
 	\begin{split}
 		&\frac{4c_{1}t}{(2\alpha_{0}+2t+p-2)^{2}}\int_{\Omega}\left|\nabla \left(f^{\frac{\alpha_{0}+t-1}{2}+\frac{p}{4} }\eta \right)\right|^2   \\ &\leq\frac{c_{1}t}{2}\int_{\Omega}f^{\alpha_{0}+t+\frac{p}{2}-3}|\nabla f |^2\eta^2
 		+\frac{8c_{1}t}{(2\alpha_{0}+2t+p-2)^{2}}\int_{\Omega} f^{\alpha_{0}+t-1+\frac{p}{2}}|\nabla\eta|^2.
 	\end{split}
 \end{align}
 Coupling \eqref{equ 4.11} and \eqref{equ 4.12} provides
 \begin{align}\label{equ 4.13}
 	\begin{split}
 		\sigma \int_{\Omega} f^{\alpha_{0}+\frac{p}{2}+t}\eta^2
 		&+\frac{4c_{1}t}{(2\alpha_{0}+2t+p-2)^2}\int_{\Omega}   \left|\nabla \left(f^{\frac{\alpha_{0}+t-1}{2}+\frac{p}{4} }\eta\right)\right|^2 \\
 		&\leq  2(n-1)K  \int_{\Omega} f^{\alpha_{0}+t+\frac{p}{2}-1}\eta^2
 		+\frac{4(p+1)^2 }{c_{1}t} \int_{\Omega} f^{\alpha_{0}+\frac{p}{2}+t-1}|\nabla\eta|^2\\
 		&+\frac{8c_{1}t}{(2\alpha_{0}+2t+p-2)^2}\int_{\Omega} f^{\alpha_{0}+t+\frac{p}{2}-1}|\nabla\eta|^2 .
 	\end{split}
 \end{align}
  Now choose $c_{3},c_{4}$  such that
 \begin{align*}
 	\frac{c_{3}}{t}\leq  \frac{4c_{1}t}{(2\alpha_{0}+2t+p-2)^2}\quad\text{and}\quad
 	\frac{8c_{1}t}{(2\alpha_{0}+2t+p-2)^2}+\frac{4(p+1)^2}{c_{1}t} \leq\frac{c_{4}}{t}.
 \end{align*}
After proper simplification, we obtain
 \begin{align}
 	\label{equ 4.14}
 	\begin{split}
 		& \sigma \int_{\Omega} f^{\alpha_{0}+\frac{p}{2}+t}\eta^2
 		+
 		\frac{c_3}{t}\int_{\Omega}   \left|\nabla \left(f^{\frac{\alpha_{0}+t-1}{2}+\frac{p}{4} }\eta\right)\right|^2 \\
 		&\leq \, 
 		2(n-1)K  \int_{\Omega} f^{\alpha_{0}+t+\frac{p}{2}-1}\eta^2
 		+
 		\frac{c_{4} }{t} \int_{\Omega} f^{\alpha_{0}+\frac{p}{2}+t-1}\left|\nabla\eta\right|^2.
 	\end{split}
 \end{align}
 From Saloff-Coste's Sobolev embedding inequality, we have
 \[\left\|f^{\frac{\alpha_{0}+t-1}{2}+\frac{p}{4} }\eta\right\|_{L^{\frac{2n}{n-2}}(\Omega)}^2\leq e^{C_n(1+\sqrt{K}R)}V^{-\frac{2}{n}}R^{2}\left(\int_{\Omega}\left|\nabla \left(f^{\frac{\alpha_{0}+t-1}{2}+\frac{p}{4} }\eta\right)\right|^2+R^{-2}\int_{\Omega} f^{ \alpha_{0}+t +\frac{p}{2} -1 }\eta ^2\right). \]
 Inserting the above formula into \eqref{equ 4.14}, we immediately gain 
 \begin{align}\label{equ 4.15}
 	\begin{split}
 		& \sigma \int_{\Omega} f^{\alpha_{0}+\frac{p}{2}+t}\eta^2
 		+
 		\frac{c_{3}}{t }e^{-C_n(1+\sqrt{K}R)}V^{\frac{2}{n}}R^{-2}\left\|f^{\frac{\alpha_{0}+t-1}{2}+\frac{p}{4} }\eta\right\|_{L^{\frac{2n}{n-2}}(\Omega)}^{2}\\
 		&\leq \, 
 		2(n-1)K  \int_{\Omega} f^{\alpha_{0}+t+\frac{p}{2}-1}\eta^2+\frac{c_{4}}{ t }\int_{\Omega} f^{\alpha_{0}+t+\frac{p}{2}-1}|\nabla\eta|^2
 		+\frac{c_{3}}{ t }\int_{\Omega} R^{-2}f^{ \alpha_{0} +\frac{p}{2}+t-1 }\eta ^2.
 	\end{split}
 \end{align}
Let $$c_{n,p,q,r,\gamma}=\max\left\{C_n+1, \frac{ a_{3}^2}{c_{1}\,\sigma}\right\}\quad\text{and }\quad t_{0} = c_{n,p,q,r,\gamma}(1+\sqrt{K} R).$$
   We now select $t$ such that $t\geq t_{0}$. Since
 \begin{align*}
 	2(n-1)K  R^2\leq\frac{ 2(n-1)}{c_{p,q,n,\gamma}^2}t_{0}^2\quad \text{ and}\quad \frac{c_{3}}{t}\leq \frac{c_{3}}{c_{p,q,n,\gamma}},
 \end{align*}
  we  choose  $c_5 = c_5(n,p,q,r,\gamma)>0$ such that
 \begin{align}\label{a5}
 	2(n-1)K  R^2+\frac{c_{3}}{t}\leq c_{5}t_{0}^2 = c_{5} c_{n,p,q,r,\gamma}^{2} \left(1+\sqrt{K} R\right)^2.
 \end{align}
 It follows from \eqref{equ 4.15} and (\ref{a5}) that
 \begin{align}\label{integral inequality}
 	\begin{split}
 		&\sigma \int_{\Omega} f^{\alpha_{0}+\frac{p}{2}+t}\eta^2
 		+
 		\frac{c_3}{ t }e^{-t_{0}}V^{\frac{2}{n}}R^{-2}\left\|f^{\frac{\alpha_{0}+t-1}{2}+\frac{p}{4} }\eta\right\|_{L^{\frac{2n}{n-2}}(\Omega)}^2\\
 		\leq & \,
 		c_{5}t_{0}^2R^{-2} \int_{\Omega} f^{\alpha_{0}+\frac{p}{2}+t-1}\eta^2+\frac{c_{4}}{t }\int_{\Omega} f^{\alpha_{0}+\frac{p}{2}+t-1}|\nabla\eta|^2.
 	\end{split}
\end{align}
Consequently, we obtain the desired integral inequality.
 \subsection{$L^{\theta}$ bound of gradient and Moser iteration}\label{section4.2}
 In this section, we prove the $L^{\theta}$ bound of $f$ in a suitable ball and carry out the iteration procedure. These statements are included in the following two lemmas respectively.
 
 \begin{lem}\label{L Theta Bound}
	Let $(M^{n},g)$ be a complete Riemannian manifold satisfying $\operatorname{Ric}(M)\ge -(n-1)K g$ for some constant $K\ge 0$. $f=|\nabla \omega|^2$ is the same as in the previous section, and we  denote $\;\theta = \left(\alpha_{0}+t_{0}+\frac{p}{2}-1\right)\frac{n}{n-2}$. Let V  be the volume of geodesic ball $B(o,R)$. Then there exists a positive constant $c_8 = c_{8}(n,p, q,r,\gamma)$ such that
 	\begin{align}\label{lpbpund}
 		\|f \|_{L^{\theta}(B(o,3R/4))}\leq c_8V^{\frac{1}{\theta}} \frac{t_{0}^2}{ R^2}.
 	\end{align}
 \end{lem}
 \begin{proof}
 	We take $t=t_{0}$ in \eqref{integral inequality} to get
 	\begin{align}\label{ineqauality with t0}
 		\begin{split}
 			&\sigma \int_{\Omega} f^{\alpha_{0}+\frac{p}{2}+t_{0}}\eta^2
 			+
 			\frac{c_3}{ t_{0} }e^{-t_{0}}V^{\frac{2}{n}}R^{-2}\left\|f^{\frac{\alpha_{0}+t_{0}-1}{2}+\frac{p}{4} }\eta\right\|_{L^{\frac{2n}{n-2}}(\Omega)}^2\\
 			\leq & \,
 			c_{5}t_{0}^2R^{-2} \int_{\Omega} f^{\alpha_{0}+\frac{p}{2}+t_{0}-1}\eta^2+\frac{c_{4}}{t_{0} }\int_{\Omega} f^{\alpha_{0}+\frac{p}{2}+t_{0}-1}|\nabla\eta|^2.
 		\end{split}
 	\end{align}
 	Decompose the region $\Omega$ into two disjoint parts $\Omega_{1}$ and $\Omega_{2}$ as follows
 	\begin{align}\nonumber
 		\Omega=\Omega_{1}\cup \Omega_{2},\quad \Omega_{1}\cap\Omega_{2}=  \varnothing,\quad\Omega_{1}=\left\{f\geq  \frac{2c_{5}t_{0}^2}{\sigma R^{2}}\right\}.
 	\end{align}
    Since the inequality 
 	\begin{equation*}
 		c_{5}t_{0}^{2}R^{-2} \int_{\Omega_{1}} f^{\alpha_{0}+\frac{p}{2}+t_{0}-1}\eta^2
 		\leq
 		\frac{\sigma}{2}\int_{\Omega_{1}} f^{\alpha_{0}+\frac{p}{2}+t_{0}}\eta^2
 	\end{equation*}
    holds in  $\Omega_{1}$, a direct computation yields
 	\begin{align}\label{equ 4.20}
 		\begin{split}
 			c_{5}t_{0}^2R^{-2} \int_{\Omega} f^{\alpha_{0}+\frac{p}{2}+t_{0}-1}\eta^2	
 			\leq
 			\frac{\sigma}{2}\int_{\Omega} f^{\alpha_{0}+\frac{p}{2}+t_{0}}\eta^2+
 			\frac{2c_{5}t_{0}^2}{R^2} \left(\frac{2c_{5}t_{0}^2}{\sigma R^2}\right)^{\alpha_{0}+\frac{p}{2} +t_{0}-1 }V.
 		\end{split}
 	\end{align}
   We infer from \eqref{ineqauality with t0} and \eqref{equ 4.20} that	  
 	\begin{align}\label{equ 4.21}
 		\begin{split}
 			&\frac{\sigma}{2}\int_{\Omega} f^{\alpha_{0}+\frac{p}{2}+t_{0}}\eta^2+ \frac{c_3}{ t_{0} }e^{-t_{0}}V^{\frac{2}{n}}R^{-2}\left\|f^{\frac{\alpha_{0}+t_{0}-1}{2}+\frac{p}{4} }\eta\right\|_{L^{\frac{2n}{n-2}}(\Omega)}^2\\
 			&\leq \frac{c_{5}t_{0}^2}{R^2} \left(\frac{2c_{5}t_{0}^2}{ \sigma R^2}\right)^{\alpha_{0}+\frac{p}{2} +t_{0}-1 }V
 			+\frac{c_{4}}{ t_{0} }\int_{\Omega} f^{\alpha_{0}+\frac{p}{2}+t_{0}-1}|\nabla\eta|^2.
 		\end{split}
 	\end{align}
 	Now we select the function $\eta=\eta_{0}^{\alpha_{0}+\frac{p}{2}+t_{0}}$, where $\eta_{0}\in C^{\infty}_{0}(B(o,R))$ satisfies 
 	\[\begin{cases}
 		0\leq\eta_0\leq 1,\quad \eta_0\equiv 1\text{ in }  B(o,\frac{3R}{4});\\
 		|\nabla\eta_0|\leq\frac{\tilde{C}(n)}{R}.
 	\end{cases}\]
 	It can be easily seen that
 	\begin{align*}
 		c_{4}R^{2} |\nabla\eta|^2\leq c_{4}\tilde{C}^{2} \left(\alpha_{0}+\frac{p}{2}+t_{0}\right )^2\eta ^{\frac{2\alpha_{0}+2t_{0}+p-2}{\alpha_{0}+p/2+t_{0}}}
 		\leq c_{6}t^2_0\eta^{\frac{2\alpha_{0}+p+2t_{0}-2}{\alpha_{0}+p/2+t_{0}}}.
 	\end{align*}
    Using H\"{o}lder's inequality and Young's inequality, we obtain 
 	\begin{align}\label{equ 4.22}
 		\begin{split}
 			\frac{c_{4}}{t_{0}}\int_{\Omega}f^{\frac{p}{2}+\alpha_{0}+t_{0}-1}|\nabla\eta|^2
 			\leq &\frac{c_6t_{0}}{R^2}  \left(\int_{\Omega}f^{\alpha_{0}+t_{0}+ \frac{p}{2} }\eta^2\right)^{\frac{\alpha_{0}+p/2+t_{0}-1}{\alpha_{0}+p/2+t_{0}}}V^{\frac{ 1}{\alpha_{0}+t_{0}+ p/2 }}\\
 			\leq &\frac{\sigma}{2}\left(\int_{\Omega}f^{ \alpha_{0}+t_{0}+\frac{p}{2} }\eta^2 + \left(\frac{2c_{6}t_{0} }{\sigma R^2}\right)^{ \alpha_{0}+t_{0}+p/2 }V\right).
 		\end{split}
 	\end{align}
Inserting formulas \eqref{equ 4.20} and \eqref{equ 4.22} into \eqref{ineqauality with t0} yields
 	\begin{align}\label{equ 4.23}
 		\begin{split}
 			&\left(\int_{\Omega}f^{\frac{n(\alpha_{0}+p/2+t_{0}-1)}{n-2}}\eta^{\frac{2n}{n-2}}\right)^{\frac{n-2}{n}}\\
 			\leq &\frac{t_{0}}{c_3} e^{t_{0}}V^{1-\frac{2}{n}}R^2\left[\frac{2c_5t_{0}^2}{R^2} \left(\frac{2c_{5}t_{0}^2}{\sigma R^2}\right)^{\alpha_{0}+t_{0}+\frac{p}{2} -1 } + \frac{c_{6}t_{0}}{R^2} \left(\frac{2c_{6}t_{0} }{\sigma R^2}\right)^{\alpha_{0}+t_{0}+\frac{p}{2} -1 }\right]\\
 			\leq &c_7^{t_{0}}e^{t_{0}}V^{1-\frac{2}{n}}t_{0}^3\left( \frac{t_{0}^2}{ R^2}\right)^{\alpha_{0}+t_{0}+\frac{p}{2} -1}.
 		\end{split}
 	\end{align}
 	Choose $c_{7}$ such that
 	\[c_{7}^{t_{0}} \geq \frac{2c_{5}}{c_{3}}\left(\frac{2c_{5}}{\sigma }\right)^{\alpha_{0}+t_{0}+\frac{p}{2}-1}
 	+\frac{c_{6}}{c_3}\left(\frac{2c_{6}}{\sigma t_{0}}\right)^{\alpha_{0}+t_{0}+\frac{p}{2}-1}.\]
   We denote
 	$$
 	c_8 = t_0^{\frac{3}{\alpha_{0}+t_0+p/2-1}}c_{7}^{\frac{t_0}{\alpha_{0}+t_0+p/2 -1}}
 	$$
 	and raise both sides of \eqref{equ 4.23} to the power 
    $1/(\alpha_{0}+\frac{p}{2}+t_{0}-1)$. This leads to
 	\begin{align*}
 		\left\|f\eta^{\frac{2}{\alpha_{0}+t_0+p/2-1}}\right\|_{L^{\theta}(\Omega)}\leq c_8V^{\frac{1}{\theta}} \frac{t_0^2}{ R^2}.
 	\end{align*}
 	The above formula implies \eqref{lpbpund}  since $\eta\equiv 1$ in $B(o,\frac{3R}{4})$. 
 \end{proof} 	 
Then we apply the Nash-Moser iteration to obtain the $L^{\infty}$ bound of $f$
on the geodesic ball $B(o,\frac{R}{2})$.
 \begin{lem}\label{L infinity bound}
 	Same notations and assumptions as in $\lemref{L Theta Bound}$,   there exists a constant $c_{11} = c_{11}(n,p,q,r,\gamma)>0$ such that
 	\begin{align*}
 		\|f\|_{L^{\infty}(B(o,R/2))}\leq & c_{11}\frac{(1+\sqrt{K}R)^2}{R^2}.
 	\end{align*}
 \end{lem}
 \begin{proof}
 	By omitting the term involving $\sigma$ in \eqref{integral inequality}, we obtain
 	\begin{align}\label{equ 4.24}
 		\begin{split}
 			&\frac{c_3}{t}e^{-t_{0}}V^{\frac{2}{n}}R^{-2}\left\|f^{\frac{\alpha_{0}+t-1}{2}+\frac{p}{4} }\eta\right\|_{L^{\frac{2n}{n-2}}(\Omega)}^2
 			\\&	\leq 
 			c_{5}t_{0}^2R^{-2} \int_{\Omega} f^{\alpha_{0}+\frac{p}{2}+t-1}\eta^2+\frac{c_4}{t }\int_{\Omega} f^{\alpha_{0}+\frac{p}{2}+t-1}|\nabla\eta|^2.		
 		\end{split}
 	\end{align}
    For $k\in \BN_{+}$, we introduce a family of concentric balls $\Omega_{k}=B(o,r_{k})$, where  
 	\begin{equation*}
 	 r_{k}=\frac{R}{2}+\frac{R}{4^{k}}.
 	\end{equation*}
 	Choose $\eta_{k}$ such that
 	\begin{equation*}
 		\eta_{k}\in C^{\infty}(\Omega_{k}), \; 0\le\eta_{k}\le 1,\; \eta_{k}\equiv\,1\;\text{in}\;\Omega_{k+1}\;\,\text{and}\;|\nabla \eta_{k}|\le \frac{\tilde{C}(n)4^{k}}{R}.
 	\end{equation*}
 	Replacing $\eta$ by $\eta_{k}$ in \eqref{equ 4.24} gives
 	\begin{equation*}
 		c_{3}e^{-t_{0}}V^{\frac{2}{n}} \left\|f^{\frac{\alpha_{0}+t-1}{2}+\frac{p}{4} }\eta_{k}\right\|_{L^{\frac{2n}{n-2}}(\Omega_{k})}^2
 		\leq  \left(c_{5}t_{0}^{2}t +c_{4} \tilde{C}^{2}16^{k}\right)\int_{\Omega_{k}} f^{\alpha_{0}+\frac{p}{2}+t-1}.
 	\end{equation*}
 	From now on, we set $\theta_{1}=\theta, \theta_{k+1}=\frac{n\theta_{k}}{n-2}$ and  choose $t=t_{k}$ to ensure \[ t_{k}+\frac{p}{2}+\alpha_{0}-1=\theta_{k}.\]
 	Then we arrive at
 	\begin{align*}
 		c_{3} \left(\int_{\Omega_{k}}f^{\theta_{k+1}}\eta_k^\frac{2n}{n-2}\right)^{\frac{n-2}{n}}
 		\leq & e^{ t_{0}}V^{-\frac{2}{n}}\left(c_{5}t_{0}^2\left(t_{0}+\frac{p}{2}+\alpha_{0}-1\right)\left(\frac{n}{n-2}\right)^k + c_{4} \tilde{C}^{2}16^{k}\right)\int_{\Omega_{k}} f^{\theta_{k}},
 	\end{align*}
    Choose $c_{9}$ such that
 	$$
 	c_{3}c_{9}t_{0}^3\geq \max\left\{c_{5}t_{0}^2\left(\alpha_{0}+t_0+\frac{p}{2}-1\right),\, c_{4} \tilde{C}^{2} \right\}.
 	$$
 	Since  $\frac{n}{n-2}<16$ for $n>2$, we deduce that
 	\begin{align}\label{equ 4.25}
 		\left(\int_{\Omega_{k}}f^{\theta_{k+1}}\eta_k^\frac{2n}{n-2}\right)^{\frac{n-2}{n}}
 		\leq &2c_{9}t_{0}^3 e^{ t_{0}}V^{-\frac{2}{n}} 16^{k} \int_{\Omega_{k}} f^{\theta_{k}}.
 	\end{align}
 	Taking both sides of \eqref{equ 4.25} to the power $\frac{1}{\theta_{k}}$, it yields
 	\begin{align}\label{iteration formula}
 		\|f\|_{L^{\theta_{k+1}}(\Omega_{k+1})}
 		\leq &\left(2c_{9}t_{0}^{3} e^{ t_{0}}V^{-\frac{2}{n}}\right)^{\frac{1}{\theta_{k}}} 16 ^{\frac{k}{\theta_{k}}}\|f\|_{L^{\theta_{k}}(\Omega_{k})}.
 	\end{align}
  Since 
 	\[ \sum_{k=1}^{\infty}\frac{1}{\theta_{k}}=\frac{n}{2\theta_{1}} \quad and \quad \sum_{k=1}^{\infty}\frac{k}{\theta_{k}}=\frac{n^{2}}{4\theta_{1}}, \]
 	we iterate \eqref{iteration formula} to obtain
 	\begin{align}\label{iteration result}
 		\begin{split}
 			\|f\|_{L^{\infty}(B(o,R/2))}\leq &\left(2 c_{9}t_{0}^3 e^{ t_{0}} \right)^{\sum_{k=1}^{\infty}\frac{1}{\theta_{k}}} 16 ^{\sum_{k=1}^{\infty}\frac{k}{\theta_{k}}}  V^{-\frac{1}{\theta}} \|f\|_{L^{\theta}(B(o,3R/4))} \\ \triangleq& \;c_{10}V^{-\frac{1}{\theta}} \|f\|_{L^{\theta}(B(o,3R/4))}.
 		\end{split}			
 	\end{align}
 	Ultimately, we deduce from \eqref{lpbpund} and \eqref{iteration result} that
 	\begin{equation*}
 		\|f\|_{L^{\infty}(B(o,R/2))}\leq c_{8}c_{10}c_{n,p,q,r,\gamma}^{2} \frac{(1+\sqrt{K}R)^2}{R^2}\triangleq c_{11}\frac{(1+\sqrt{K}R)^2}{R^2}. \qedhere
 	\end{equation*}
 \end{proof}
 \subsection{The case $n=2$.} One can easily see that the above argument requires $n>2$. In fact, with a slight adjustment, this approach remains valid for $n=2$.  In view of \lemref{salof}, we need to choose a fixed 
 $\hat{n}>2$ to keep the Sobolev embedding inequality valid. In other words, we use the following inequality for  $f\in C^{\infty}_{0}(B)$ instead
 \begin{equation}\label{two dim inequ}
 	\|f\|_{L^{\frac{2\hat{n}}{\hat{n}-2}}}^2\leq e^{C_{\hat{n}}(1+\sqrt{K}R)}\,V^{-\frac{2}{\hat{n}}}R^2\left(\int|\nabla f|^2+R^{-2}f^2\right).
 \end{equation}
 Without loss of generality, we set $\hat{n}=3$ and derive from \eqref{two dim inequ} that
 \begin{equation}\nonumber
 	\|f^{\frac{\alpha_{0}+t-1}{2}+\frac{p}{4} }\eta \|_{L^{6}(B)}^2\leq e^{C(1+\sqrt{K}R)}\,V^{-\frac{2}{\hat{3}}}R^2\left(\int\left|\nabla \left(f^{\frac{\alpha_{0}+t-1}{2}+\frac{p}{4} }\eta\right) \right|^2+R^{-2}\int f^{\alpha_{0}+t+\frac{p}{2}-1 }\eta ^2\right).
 \end{equation}
 
 \noindent Proceeding in a similar manner, we infer from \eqref{equ 4.14} and the above formula  that
 \begin{align}\label{another1}
 	\begin{split}
 		& \sigma \int_{\Omega} f^{\alpha_{0}+\frac{p}{2}+t}\eta^2
 		+
 		\frac{c_{3}}{t }e^{-C(1+\sqrt{K}R)}V^{\frac{2}{3}}R^{-2}\left\|f^{\frac{\alpha_{0}+t-1}{2}+\frac{p}{4} }\eta\right\|_{L^{6}(\Omega)}^{2}\\
 		&\leq \, 
 		\left(2(n-1)K+\frac{c_{3}}{tR^{2}} \right) \int_{\Omega} f^{\alpha_{0}+t+\frac{p}{2}-1}\eta^2+\frac{c_{4}}{ t }\int_{\Omega} f^{\alpha_{0}+t+\frac{p}{2}-1}|\nabla\eta|^2.
 	\end{split}
 \end{align}
 Then we analogously get an integral inequality
 \begin{align}\label{another2}
 	\begin{split}
 		&\sigma \int_{\Omega} f^{\alpha_{0}+\frac{p}{2}+t}\eta^2
 		+
 		\frac{c_3}{ t }e^{-t_{0}}V^{\frac{2}{3}}R^{-2}\left\|f^{\frac{\alpha_{0}+t-1}{2}+\frac{p}{4} }\eta\right\|_{L^{6}(\Omega)}^{2}\\
 		\leq & \,
 		c_{5}t_{0}^2R^{-2} \int_{\Omega} f^{\alpha_{0}+\frac{p}{2}+t-1}\eta^2+\frac{c_{4}}{t }\int_{\Omega} f^{\alpha_{0}+\frac{p}{2}+t-1}|\nabla\eta|^2.
 	\end{split}
 \end{align}
 Following the main line of the proof of \lemref{L Theta Bound} in the previous section, we have
 \begin{equation}\label{another3}
 	\|f \|_{L^{\theta}(B(o,3R/4))}\leq c_{12}V^{\frac{1}{\theta}} \frac{t_{0}^2}{ R^2},
 \end{equation}
 where  $\theta=3\left(\alpha_{0}+t_{0}+p/2-1\right)$ in this case.
 
 We then take $\theta_{1}=\theta,\theta_{k+1}=3\theta_{k}$ and $\Omega_{k}$ is the same as above.
 Using again the Nash-Moser iteration  leads to
 \begin{equation}\label{another4}
 	\|f\|_{L^{\infty}(B(o,R/2))}\leq c_{13}V^{-\frac{1}{\theta}} \|f\|_{L^{\theta}(B(o,3R/4))}\,.
 \end{equation}
 Consequently, the gradient estimate infers from  $\eqref{another3}$ and \eqref{another4}. 
 
 		\section{Proof of Main Theorems}	
  Now we are ready to prove Theorems \ref{thm1.1}, \ref{liouville}, \ref{harnack} and \corref{cor1.2}.\\
    \noindent{\bf Proof of Theorem 1.1:} From the above discussion, we obtain
 	\begin{equation}\label{estiamte for gradient omega}
 		\sup_{B(o,\frac{R}{2})}|\nabla \omega|\le \frac{C_{0}(1+\sqrt{K}R)}{R},
 	\end{equation}
 	where $C_{0}$ depends on $n,p,q,r$ and $\gamma$ and has an explicit expression \begin{equation*}
 		C_{0}=\begin{cases}
 			\sqrt{c_{11}}, &\quad n\ge 3,\\
 			\sqrt{c_{12}c_{13}}, &\quad n=2.\\
 		\end{cases}
 	\end{equation*}
 	  
 	  In order to derive the results for $u$, we use the transformation introduced in Section 2 conversely. We treat three distinct cases based on the sign of $b$.
 	  \\
 	  (i). If $b>0$, using $v=\frac{\gamma}{b}u^{b}$ and $\omega=-(p-1)\log v$, we immediately get
 	    \begin{equation}\label{trans from omega to u}
 	        	|\nabla \omega|=\frac{b(p-1)|\nabla u|}{u}.
 	     \end{equation}
 	  
 	Since $u$ is a positive solution to \eqref{main equ}, we combine \eqref{estiamte for gradient omega} and \eqref{trans from omega to u}, and then convert $\omega$ back to $u$ to obtain
 	$$\sup_{B(o,\frac{R}{2})} \frac{|\nabla u|}{u}\leq C\frac{(1+\sqrt K R)}{R}, $$
 	where the new constant $C=C(n,p,q,r,\gamma)$. \\
 	(ii). If $b<0$, making use of $v=-\frac{\gamma}{b}u^{b}$  and also $\omega=-(p-1)\log v$ leads to
 	\begin{equation*}
 		|\nabla \omega|=\frac{-b(p-1)|\nabla u|}{u}.
 	\end{equation*}
 	The result follows by the same argument as above, since $-b>0$.\\
 	(iii). If $b=0$, we just use $\omega=v=1/(p-1)\log u$ instead and proceed as in case (i) to reach the desired conclusion.
 	This ends the proof.\qed 
 	\vspace{0.5em}\\
 	\noindent{\bf Proof of Corollary 1.4:} We deduce it from Theorem 1.1. Since \eqref{condition1 in thm1.1} implies that
 	\begin{equation}\label{equ 5.2}
 		a\ge 0,\quad q+r\le \frac{n+1}{n-1}\gamma(p-1),
 	\end{equation}
 	and
 	\begin{equation}\label{equ 5.3}
 		a\le 0,\quad q+r\ge \frac{n+1}{n-1}\gamma(p-1).
 	\end{equation}
 	Combining \eqref{equ 5.2} and \eqref{condition2 in thm1.1} yields that
 		\[ a\ge 0 \quad \text{and} \quad q<\frac{n+3}{n-1}\gamma(p-1).\]	
 	Similarly, the union of \eqref{equ 5.3} and \eqref{condition2 in thm1.1} is
 	$a\le 0$ and $q+r>\gamma(p-1)$.  \qed 
 	\vspace{0.5em}\\
 	\noindent{\bf Proof of Theorem 1.5:} We take $K=0$ in \thmref{thm1.1} and arrive at
 	\begin{equation}\label{equ 5.4}
 	\sup_{B(o,R/2)} \frac{|\nabla u|}{u}\le \frac{C(n,p,q,r,\gamma)}{R}.
 	\end{equation}
 	This implies $|\nabla  u|=0$ by letting $R\to \infty$ in \eqref{equ 5.4}. So $u$ is  constant. \qed 
 	\vspace{0.5em}\\
 	\noindent{\bf Proof of Theorem 1.6:}\,
 	For any $z\in M$, we infer from \thmref{thm1.1} that the following inequality holds in $B(z,R/2)$
 	\begin{align}\label{equ 5.6}
 		|\nabla \log u(z)| 
 		\leq \frac{ C(n,p,q,r,\gamma)(1+\sqrt{K}R)}{R}.
 	\end{align}
 	Hereafter we omit the bracket and simply write as  $C$. Letting $R\to \infty$ yields
 	$$
 	|\nabla \log u(z)|\leq C \sqrt{K}, \quad \forall\, z\in M.
 	$$
 		
 	For fixed  $y\in M$, we can choose a  minimizing geodesic  $\rho=\rho(t)$ which minimizes the line between $y$ and $z$
 	$$
 	\rho:[0,d]\to M,\quad\rho(0)=y, \quad \rho(d)=z,
 	$$
 	where $d=d(y,z)$ denotes the distance from $y$ to $z$. It is obvious that
 	\begin{align}\label{equ 5.8}
 		|\log u(z)-\log u(y)|=\left|\int_0^d\frac{d}{dt}\log u\circ\rho(t)\,\mathrm{d}t\right|.
 	\end{align}
 	Due to
 	\begin{align}\label{equ 5.9}
 		\left|\frac{d}{dt}\log u\circ\rho(t)\right|\leq |\nabla \log u||\rho'(t)| \le C\sqrt{K},
 	\end{align}
 	it follows from \eqref{equ 5.8} and \eqref{equ 5.9} that
 	\begin{equation*}
 		\left|\frac{u(z)}{u(y)}\right|\le e^{C(n,p,q,r,\gamma)\sqrt{K}d(y,z)}.
 	\end{equation*}
    Thus we complete the proof. \qed \\
\section{Global gradient estiamtes: Proof of Theorem 1.6}
 We shall use the local gradient estimates to derive a corresponding global version. By letting $R\to \infty$ in 
 	$$
 \sup_{B(o,\frac{R}{2})} \frac{|\nabla u|}{u}\leq C\frac{(1+\sqrt K R)}{R},
 $$
it  implies that
$$ \frac{|\nabla u|}{u}\le C(n,p,q,r,\gamma)\sqrt{K}$$ 
for any $x\in M$. In this section, we specify the constant and prove Theorem \ref{global estimate}.  We first give some technical lemmas. To be specific, we consider equations for $\omega$, namely equations \eqref{equ1 for omega}, \eqref{equ2 for omega} and \eqref{equ3 for omega}, and then derive some corresponding  new inequalities for redefined $f_{i}$, which have the following unified form
	\[\mathcal{L} (f_{i}^{\alpha})\geq 2\alpha f_{i}^{\alpha-1}\left(k_{i}f_{i}-l_{i}|\nabla f_{i}|\right).\]
For later use, we define
\begin{equation}\label{def of yi}
	y_{1}=\frac{(n-1)^{2}K}{c^{2}}, \quad y_{2}=\frac{(n-1)K}{A_{0}},\quad
		y_{3}=\frac{(n-1)^{2}K}{(p-1)^{2}}, \quad y_{4}=\frac{(n-1)K}{(p-1)^{2}B_{0}},
\end{equation}
where $A_{0}$ and $B_{0}$ are given by \eqref{def of A0} and $\eqref{def of B0}$ respectively. Recall $f=|\nabla \omega|^{2}$ and for $i\in\{1,2,3,4\}$ and any $\delta>0$, set
\begin{equation*}
	f_{i}= (f-y_{i}-\delta)^{+},\quad D_{i}=\left\{f\ge y_{i}+\delta\right\}.
\end{equation*}
The following two lemmas can be viewed as global versions of lemmas \ref{estimates for b neq 0} and \ref{estimates for b=0}.
\begin{lem}\label{global estimates for b neq 0}
	Let $(M^{n},g)$ be a complete Riemannian manifold satisfying $\operatorname{Ric}(M)\ge -(n-1)K g$ for some constant $K\ge 0$.  Assume $u$ is an entire positive solution of \eqref{main equ} for $b\neq 0$ on $M$.
	
	\noindent {\rm(i).}	If   $a,n,p,q,r$ and $\gamma$ satisfy
	\begin{equation*}
		a\left(\frac{n+1}{n-1}\gamma(p-1)-r-q\right)\ge 0,
	\end{equation*}
	then there exist two positive constants $k_{1}$ and $l_{1}$ depending on $n,p,q,r,\gamma$ and $K$ such that for any $\alpha>2$, the following inequality holds
	\[\mathcal{L} (f_{1}^{\alpha})\geq 2\alpha f_{1}^{\alpha-1}\left(k_{1}f_{1}-l_{1}|\nabla f_{1}|\right).\]
	\noindent{\rm(ii).}  If for all $a\in \BR$,  $n,p,q,r$ and $\gamma$ satisfy 
	\begin{equation*}
		\gamma(p-1)<q+r<\frac{n+3}{n-1}\gamma(p-1),
	\end{equation*}
then there exist two positive constants $k_{2}$ and $l_{2}$ depending on $n,p,q,r,\gamma$ and $K$ such that for $\alpha$ large enough, the following inequality holds
		\[\mathcal{L} (f_{2}^{\alpha})\geq 2\alpha f_{2}^{\alpha-1}\left(k_{2}f_{2}-l_{2}|\nabla f_{2}|\right).\]
\end{lem}

\begin{lem}\label{gloabl estimates for b=0}
	Let $(M^{n},g)$ be a complete Riemannian manifold satisfying $\operatorname{Ric}(M)\ge -(n-1)K g$ for some constant $K\ge 0$.  Assume $u$ is an entire positive solution of \eqref{main equ} for $b= 0$ on $M$.
	
	\noindent {\rm(i).}	If   $a,n,p,q,r$ and $\gamma$ satisfy
	\begin{equation*}
		a\left(\frac{n+1}{n-1}\gamma(p-1)-r-q\right)\ge 0,
	\end{equation*}
	then there exist two positive constants $k_{3}$ and $l_{3}$ depending on $n,p,q,r,\gamma$ and $K$ such that for any $\alpha>2$, the following inequality holds
	\[\mathcal{L} (f_{3}^{\alpha})\geq 2\alpha f_{3}^{\alpha-1}\left(k_{3}f_{3}-l_{3}|\nabla f_{3}|\right).\]
	\noindent{\rm(ii).}  If for all $a\in \BR$,  $n,p,q,r$ and $\gamma$ satisfy 
	\begin{equation*}
		\gamma(p-1)<q+r<\frac{n+3}{n-1}\gamma(p-1),
	\end{equation*}
	then there exist two positive constants $k_{4}$ and $l_{4}$ depending on $n,p,q,r,\gamma$ and $K$ such that for$\alpha$ large enough, the following inequality holds
	\[\mathcal{L} (f_{4}^{\alpha})\geq 2\alpha f_{4}^{\alpha-1}\left(k_{4}f_{4}-l_{4}|\nabla f_{4}|\right).\]
\end{lem}
\begin{proof}[Proof of Lemma 6.1:]
	 We conclude from \lemref{estimates for b neq 0} that
	 \begin{equation}\label{equ 6.2}
	 	\mathcal{L} (f^{\alpha})\geq\frac{2\alpha c^{2}}{n-1}\,f^{\alpha+\frac{p}{2}}-2\alpha(n-1)Kf^{\alpha+\frac{p}{2}-1}-a_{1}\alpha f^{\alpha+\frac{p}{2}-\frac{3}{2}}|\nabla f|
	 \end{equation}
	 provided 
	 \begin{equation*}
	 	a\left(\frac{n+1}{n-1}\gamma(p-1)-r-q\right)\ge 0,
	 \end{equation*}
	 and 
	  \begin{equation}\label{equ 6.3}
	 	\mathcal{L} \left(f^{\alpha}\right)	\geq	
	 	2\alpha \sigma_{1} f^{\alpha+\frac{p}{2}}
	 	-2\alpha(n-1)Kf^{\alpha+\frac{p}{2}-1}-a_{1}\alpha f^{\alpha+\frac{p}{2}-\frac{3}{2}}|\nabla f|,
	 \end{equation}
	 provided
	 \begin{equation*}
	 	\gamma(p-1)<q+r<\frac{n+3}{n-1}\gamma(p-1).
	 \end{equation*}
	 We first claim (i). On the set $D_{1}=\left\{f\ge y_{1}+\delta\right\}$, we have
	 \begin{align*}
	 	\mathcal{L}(f_{1}^{\alpha})&=\operatorname{div}\left(\alpha f_{1}^{\alpha-1}f^{\frac{p}{2}-1}(\nabla f+(p-2)f^{-1}\langle \nabla f, \nabla \omega \rangle \nabla \omega)\right)\\
	 	&=\alpha f_{1}^{\alpha-1}\mathcal{L}(f)+\alpha(\alpha-1)f_{1}^{\alpha-2}\langle \nabla f, f^{p/2-1}A(\nabla f)\rangle,
	 \end{align*}
	 where we have used  $\nabla f=\nabla f_{1}$  in $D_{1}$.

	 Since $f_{1}=0$ on $\partial D_{1}$, following the same argument as in \cite[Theorem 2.2]{SW} (see also \cite[Lemma 6.2]{HHW3}), we can eliminate the distribution caused by $f_{1}$ on $\partial D_{1}$ and make use of $f\ge f_{1}$ and $\langle \nabla f, f^{p/2-1}A(\nabla f)\rangle\ge 0$ to obtain
	 \begin{equation}\label{equ 6.4}
	 		\mathcal{L}(f_{1}^{\alpha})\ge \frac{f_{1}^{\alpha-1}}{f^{\alpha-1}}\mathcal{L}(f^{\alpha}).
	 \end{equation}
	 Combining \eqref{equ 6.2} and \eqref{equ 6.4} yields
	 \begin{equation*}
	 	L(f_{1}^{\alpha})\ge 2\alpha f_{1}^{\alpha-1}f^{\frac{p}{2}-1}\left(\frac{c^{2}}{n-1}f^{2}-(n-1)Kf-\frac{a_{1}}{2}f^{\frac{1}{2}}|\nabla f|\right).
	 \end{equation*}
	 Note that $ y_{1}+\delta \le f\le C(n,p,q,r,\gamma)\sqrt{K}$ in $D_{1}$ and the first inequality implies
	$$ \frac{c^{2}f}{n-1}-(n-1)K\ge \frac{c^{2}\delta}{n-1}.$$
	We infer from the above inequalities that
	\begin{equation}\label{global1}
		\begin{split}
				\mathcal{L}(f_{1}^{\alpha})&\ge 2\alpha f_{1}^{\alpha-1}f^{\frac{p-1}{2}}\left(\frac{c^{2}}{n-1}f^{\frac{3}{2}}-(n-1)Kf^{\frac{1}{2}}-\frac{a_{1}}{2}|\nabla f_{1}|\right)\\
				&\ge 2\alpha f_{1}^{\alpha-1}f^{\frac{p-1}{2}}\left(\frac{c^{2}\delta}{n-1}f^{\frac{1}{2}}-\frac{a_{1}}{2}|\nabla f_{1}|\right).
		\end{split}
	\end{equation}
	Then we gain from \eqref{global1} that
	\[\mathcal{L} (f_{1}^{\alpha})\geq 2\alpha f_{1}^{\alpha-1}\left(k_{1}f_{1}-l_{1}|\nabla f_{1}|\right),\]
	where the positive constants $k_{1}$ and $l_{1}$ rely on $n,p,q,r,\gamma$ and $K$. This proves (i). 
	
	Next we prove (ii). Notice that \eqref{equ 6.4} still holds if we replace $f_{1}$ by $f_{2}$ and take corresponding set $D_{2}$ into consideration. Consequently, a slight modification of \eqref{equ 6.4}, together with \eqref{equ 6.3}, leads to
	\begin{equation}\label{equ 6.6}
		\mathcal{L}(f_{2}^{\alpha}) \ge 2\alpha f_{2}^{\alpha-1}f^{\frac{p-1}{2}}\left(f^{\frac{1}{2}}\left(\sigma_{1}f-(n-1)K\right)-\frac{a_{1}}{2}|\nabla f_{2}|\right).
	\end{equation}
	Since $ y_{2}+\delta \le f\le C(n,p,q,r,\gamma)\sqrt{K}$ in $D_{2}$, we get
	\begin{equation*}
		\lim\limits_{\alpha\to \infty} \sigma_{1} f-(n-1)K=A_{0}f-(n-1)K\ge A_{0}\delta.
	\end{equation*}
	Thus we choose $\alpha$ large enough to guarantee
	\begin{equation}\label{equ 6.7}
		\sigma_{1} f-(n-1)K> \frac{A_{0}\delta}{2}.
	\end{equation}
	Combining \eqref{equ 6.6} and \eqref{equ 6.7}, we arrive at
	\begin{equation}\label{global2}
			\mathcal{L}(f_{2}^{\alpha}) \ge 2\alpha f_{2}^{\alpha-1}f^{\frac{p-1}{2}}\left(\frac{A_{0}\delta}{2}f^{\frac{1}{2}}-\frac{a_{1}}{2}|\nabla f_{2}|\right).
	\end{equation}
	Therefore, we can similarly select $k_{2}$ and $l_{2}$ to obtain 
	\begin{equation*}
		\mathcal{L} (f_{2}^{\alpha})\geq 2\alpha f_{2}^{\alpha-1}\left(k_{2}f_{2}-l_{2}|\nabla f_{2}|\right).
	\end{equation*}
	 This finishes the proof of Lemma 6.1.
\end{proof}
\begin{proof}[Proof of Lemma 6.2:]
	The proof is parallel to that of Lemma 6.1. We only sketch the proof and indicate the differences from the previous argument. We use \lemref{estimates for b=0} and  a variation of \eqref{equ 6.4} to get
	\begin{align}
			\mathcal{L}(f_{3}^{\alpha})&\ge 2\alpha f_{3}^{\alpha-1}f^{\frac{p-1}{2}}\left(\frac{(p-1)^{2}}{n-1}f^{\frac{3}{2}}-(n-1)Kf^{\frac{1}{2}}-\frac{a_{2}}{2}|\nabla f_{3}|\right)\label{equ 6.9}
			\intertext{and}
				\mathcal{L}(f_{4}^{\alpha}) &\ge 2\alpha f_{4}^{\alpha-1}f^{\frac{p-1}{2}}\left(f^{\frac{1}{2}}\left(\sigma_{2}f-(n-1)K\right)-\frac{a_{2}}{2}|\nabla f_{4}|\right).\label{equ 6.10}
	\end{align}
	Due to $y_{3}+\delta \le f\le C(n,p,q,r,\gamma)\sqrt{K}$ in $D_{3}$, the inequality
	$$ \frac{(p-1)^{2}f}{n-1}-(n-1)K\ge \frac{(p-1)^{2}\delta}{n-1}$$
	along with \eqref{equ 6.9} gives the estimate in (i).
	For $\eqref{equ 6.10}$, it suffices to replace $A_{0}$ by $B_{0}$
	in the previous case and choose $\alpha$ large enough such that
		\begin{equation}\label{equ 6.11}
		\sigma_{2} f-(n-1)K> \frac{(p-1)^{2}B_{0}\delta}{2}.
	\end{equation}
This completes the proof of Lemma 6.2.
\end{proof}

\noindent\textbf{Proof of Theorem 1.7:} From Lemmas \ref{global estimates for b neq 0} and \ref{gloabl estimates for b=0}, under either
 \begin{equation*}
	a\left(\frac{n+1}{n-1}\gamma(p-1)-r-q\right)\ge 0
\end{equation*}
or
\begin{equation*}
		\gamma(p-1)<q+r<\frac{n+3}{n-1}\gamma(p-1),
\end{equation*}
there exist  positive constants $k_{i},l_{i}$ and $\alpha$ such that 
	\[\mathcal{L} (f_{i}^{\alpha})\geq 2\alpha f_{i}^{\alpha-1}\left(k_{i}f_{i}-l_{i}|\nabla f_{i}|\right),\quad i=1,2,3,4.\]
	
By \cite[Lemma 6.3]{HHW3},  $f_{i}\equiv 0,$ i.e. $f\le y_{i}$. Using $c=1+1/(b(p-1))$ and the definition of $A_{0}$ and $B_{0}$, through a direct but somewhat tedious calculation, we simplify the expressions in \eqref{def of yi} and obtain that
\begin{align*}
	y_1 &= (n-1)^2K\left(1-\frac{1}{\gamma(p-1)}\right)^2, &
	y_2 &= \frac{4K\left(\gamma(p-1)-1\right)^2}{\left[q+r-\gamma(p-1)\right] \left[\frac{n+3}{n-1}\gamma(p-1)-q-r\right]};\\
	y_3 &= \frac{(n-1)^2K}{(p-1)^2}, &
	y_4 &= \frac{4K}{(p-1)^2\left[q+r-1\right] \left[\frac{n+3}{n-1}-q-r\right]}.
\end{align*}
By using $f=|\nabla \omega|^{2}$, it yields 
\begin{equation}\label{global estimate for omega}
	|\nabla \omega|\le \sqrt{y_{i}}, \quad i\in \{1,2,3,4\}.
\end{equation}

To end the proof, we  substitute the expressions of $y_{i}$ into \eqref{global estimate for omega} and then proceed as in the proof of \thmref{thm1.1} to reach the conclusions after some simplifications. \qed
\section*{Acknowledgments}{ This work was partially supported by the National Natural Science Foundation of China (No. 12271423) and the Shaanxi Fundamental Science Research Project for Mathematics and Physics (No. 23JSY026).}

	\bibliographystyle{amsplain}
	\bibliography{reference}
\end{CJK}
\end{document}